\documentclass[11pt]{amsart}

\usepackage{amsmath,amssymb,amsfonts,amsthm,mathtools}
\usepackage[margin=1.08in]{geometry}
\usepackage{booktabs}
\usepackage{microtype}
\usepackage[hidelinks]{hyperref}

\newtheorem{theorem}{Theorem}[section]
\newtheorem{lemma}[theorem]{Lemma}
\newtheorem{proposition}[theorem]{Proposition}
\newtheorem{corollary}[theorem]{Corollary}
\theoremstyle{definition}
\newtheorem{question}[theorem]{Question}
\theoremstyle{remark}
\newtheorem{remark}[theorem]{Remark}
\numberwithin{equation}{section}

\newcommand{\F}{\mathbb F}
\newcommand{\Q}{\mathbb Q}
\newcommand{\Z}{\mathbb Z}
\newcommand{\ph}{\varphi}
\newcommand{\A}{\mathcal A}

\title[Distribution of supersingular isogeny classes]
{The distribution of supersingular isogeny classes of abelian varieties over finite fields}
\author{Vijaykumar Singh}
\address{Department of Mathematics, Simon Fraser University, Burnaby, British Columbia V5A 1S6, Canada}
\email{vijay.k.1@gmail.com}
\date{December 2026}

\begin{document}

\begin{abstract}
Let $G_{q,g}$ be the number of $\F_q$-isogeny classes of simple supersingular abelian varieties of dimension $g$.  Starting from exact formulas for $G_{q,g}$ in terms of the fibres of Euler's function $\ph$, we study $G_{q,g}$ as a function of $g$.  The number of $g\leq x$ with $G_{q,g}>0$ has the same order of magnitude as the number of values of $\ph$ up to $x$, so $G_{q,g}=0$ for almost all $g$; nevertheless the mean value of $G_{q,g}$ exists and is positive.  Over nonsquare fields it is $\A(1+p/(p^2-p+1))$ for $p$ odd and $\tfrac32\A$ for $p=2$, where $\A=\zeta(2)\zeta(3)/\zeta(6)$, with a strong error term.  Over square fields it is $2\A$ for every $p$, with a second-order term of exact order $(\log x)^{-2/3}$ for $p$ odd and $(\log x)^{-17/24}$ for $p=2$.  The relative size of this second-order term, normalized by the main term $2\A$, is asymptotically the proportion of classes whose endomorphism algebra over $\F_q$ is non-commutative, and the constant in the second-order term is expressed in terms of a convergent product of normalized Dedekind zeta residues of the fields $\Q(\zeta_{2^j},p^{1/2^j})$ and $\Q(\zeta_{2^{j+1}},p^{1/2^j})$.  We also determine the logarithmic growth of the number of all supersingular isogeny classes of dimension $g$ and show that for odd $p$ the nonsquare count is $\#\ph^{-1}(g)$ corrected by two terms at $p$.  For every nonsquare $q$, the equality $G_{q,g}=1$ with $g\geq3$ forces a counterexample to Carmichael's conjecture or a rigid configuration of fibres of $\ph$.  Finally, we describe base change in every degree: in particular, for nonsquare $q$, each simple supersingular class over $\F_{q^2}$ lies below exactly one or two simple classes over $\F_q$, and we compute the proportion of classes that descend.
\end{abstract}

\maketitle

\section{Introduction}

By Honda--Tate theory \cite{Honda,Tate,Waterhouse}, the isogeny classes of simple abelian varieties over a finite field $\F_q$ correspond to conjugacy classes of Weil $q$-numbers, and the supersingular ones are those of the form $\sqrt q\,\zeta$ with $\zeta$ a root of unity.  Their classification is therefore a question about cyclotomic fields, and the number of classes in a given dimension is governed by Euler's function $\ph$.  This paper studies how that number is distributed as the dimension varies.

Let $q=p^n$ and let $G_{q,g}$ denote the number of $\F_q$-isogeny classes of simple supersingular abelian varieties of dimension $g$.  For $n$ odd, \cite[Theorem~5.1]{SinghExact} gives the exact formulas
\begin{align}
G_{q,g}&=\alpha_4(2g)+\nu(g)-\nu_p(g)+2\nu_p(2g)-\delta_{g,1}+\delta_{g,2}&&(p\text{ odd}),\label{eq:odd}\\
G_{q,g}&=\alpha_{16}(2g)+4\nu(g)-\delta_{g,1}+\delta_{g,2}&&(p=2).\label{eq:two}
\end{align}
Here $\delta_{a,b}$ is the Kronecker delta, $\nu(d)$ is the number of odd $t$ with $\ph(t)=d$, $\nu_p(d)$ is the number of such $t$ divisible by $p$, and $\alpha_k(d)$ is the number of $m$ divisible by $k$ with $\ph(m)=d$.  For $n$ even, \cite[Proposition~3.1]{SinghExact} gives
\begin{equation}\label{eq:square}
G_{q,g}=2\delta_{g,1}
+\#\{m\geq3:\ph(m)=2g,\ \rho_p(m)\text{ even}\}
+\#\{m\geq3:\ph(m)=g,\ \rho_p(m)\text{ odd}\},
\end{equation}
where $\rho_p(m)$ is the common degree of the irreducible factors of $\Phi_m$ over $\Q_p$.  Formula \eqref{eq:square} corrects the aggregate expression printed in \cite[Corollary~13.8]{SMZ}; see \cite[Section~3]{SinghExact}.

These formulas reduce the behaviour of $G_{q,g}$ in $g$ to the distribution of values of Euler's function.  That distribution has two well-known and opposite features.  The set of values is thin: the number $V(x)$ of totients up to $x$ satisfies $V(x)=x/(\log x)^{1+o(1)}$ \cite{Erdos,Ford}.  On the other hand, the values are taken with large multiplicity on average: the number of $m$ with $\ph(m)\leq x$ is asymptotic to $\A x$ with $\A=\zeta(2)\zeta(3)/\zeta(6)=1.94359\ldots$ \cite{Erdos45,Dressler,Bateman}.  Both features transfer to supersingular isogeny classes.

\begin{theorem}[Vanishing for almost all dimensions]\label{thm:A}
Let $q$ be a prime power, square or not, and let
\begin{equation}
  Z_q(x)=\#\{g\leq x:G_{q,g}>0\}.
\end{equation}
Then $Z_q(x)\asymp V(x)$ for $x\geq2$, with absolute implied constants.  Consequently, for $x$ sufficiently large,
\begin{equation}
  Z_q(x)\asymp\frac{x}{\log x}\exp\Bigl(C(\log_3x-\log_4x)^2+D\log_3x-\bigl(D+\tfrac12-2C\bigr)\log_4x\Bigr),
\end{equation}
where $\log_k$ is the $k$-fold iterated logarithm and $C=0.81781\ldots$, $D=2.17696\ldots$ are Ford's constants \cite{Ford}.  In particular, $G_{q,g}=0$ for a set of dimensions $g$ of natural density $1$.
\end{theorem}

This strengthens \cite[Corollary~13.6]{SMZ}, which shows that there are infinitely many $g$ for which no simple supersingular abelian variety of dimension $g$ exists.

\begin{theorem}[Mean value over nonsquare fields]\label{thm:B}
Let $q=p^n$ with $n$ odd.  There is an absolute constant $c>0$ such that, for $x\geq3$,
\begin{equation}
  \frac1x\sum_{g\leq x}G_{q,g}=c_q+O_p\Bigl(\exp\bigl(-c\sqrt{\log x\,\log\log x}\bigr)\Bigr),
  \qquad
  c_q=
  \begin{cases}
  \A\Bigl(1+\dfrac{p}{p^2-p+1}\Bigr),&p\text{ odd},\\[2ex]
  \dfrac32\,\A,&p=2,
  \end{cases}
\end{equation}
where $\A=\zeta(2)\zeta(3)/\zeta(6)$.
\end{theorem}

Thus there are on average about $1.94$ simple supersingular classes per dimension in large characteristic, the average is largest for $p=2$ and $p=3$ (about $2.92$ and $2.78$), and it decreases to $\A$ as $p\to\infty$.  By Theorem~\ref{thm:A} this average is carried by a set of dimensions of density zero.

\begin{theorem}[All supersingular classes]\label{thm:C}
Let $q=p^n$, and let $T_{q,g}$ be the number of $\F_q$-isogeny classes of supersingular abelian varieties of dimension $g$, simple or not \textup{(}with $T_{q,0}=1$\textup{)}.  Then
\begin{equation}\label{eq:euler}
  \sum_{g\geq0}T_{q,g}X^g=\prod_{k\geq1}(1-X^k)^{-G_{q,k}} .
\end{equation}
Let $c_q$ denote the mean value of $G_{q,g}$ over $g$: $c_q=\A(1+p/(p^2-p+1))$ for $n$ odd and $p$ odd, $c_q=\tfrac32\A$ for $n$ odd and $p=2$, and $c_q=2\A$ for $n$ even.  Then
\begin{equation}
  \log T_{q,g}\sim\pi\sqrt{\tfrac23\,c_q\,g}\qquad(g\to\infty).
\end{equation}
In particular $\log T_{q,g}\sim2\pi\sqrt{\A g/3}$ over every square field.
\end{theorem}

The remaining results are as follows.  Over square fields the mean value of $G_{q,g}$ is $2\A$, independently of $p$ (Theorem~\ref{thm:D}); and the second-order term, of order $(\log x)^{-2/3}$ for $p$ odd and $(\log x)^{-17/24}$ for $p=2$, does depend on $p$ (Theorem~\ref{thm:second}).  This term has a geometric meaning: its relative size, normalized by the main term $2\A$, is asymptotically the proportion, among simple supersingular classes of dimension at most $x$ over a square field, of those whose endomorphism algebra over $\F_q$ is non-commutative (Corollary~\ref{cor:noncomm}).  For $n$ odd and $p$ odd, the count is the full fibre size $A(g)=\#\ph^{-1}(g)$ corrected by two terms at $p$ (Proposition~\ref{prop:fibre}); this identifies the generic value of $G_{p^n,g}$ with $A(g)$ and ties its set of values to Sierpi\'nski's and Carmichael's conjectures on the multiplicities of $\ph$ (Section~\ref{sec:fibre}).  For nonsquare $q$, the equality $G_{q,g}=1$ with $g\geq3$ forces a counterexample to Carmichael's conjecture or a rigid configuration of fibres of $\ph$ (Proposition~\ref{prop:one-reduction} and Theorem~\ref{thm:one}), and a computer-assisted continuation of Carmichael's descent excludes the latter for $g<4\cdot10^{140}$ (Remark~\ref{rem:one-certified}).  Over $\F_{2^n}$ with $n$ odd, a dimension $3\leq g<910224$ carries a simple supersingular class exactly when $g$ is a value of $\ph$; this is extended to $g<2\cdot10^{1000}$ by computer (Remark~\ref{rem:two-totient}).  Finally, Theorem~\ref{thm:E} describes base change from $\F_q$ to $\F_{q^2}$ for $q$ a nonsquare: every simple supersingular class over $\F_{q^2}$ is the isotypic type of the base change of exactly one or two simple classes over $\F_q$, and the proportion of classes over $\F_{q^2}$ that descend to $\F_q$ is computed in Corollaries~\ref{cor:descent} and~\ref{cor:descent2}.  Theorem~\ref{thm:general} describes base change in every degree.

Theorem~\ref{thm:A} is proved in Section~\ref{sec:vanishing}, Theorem~\ref{thm:B} in Section~\ref{sec:local}, and Theorem~\ref{thm:C} in Section~\ref{sec:all}.  Section~\ref{sec:fibre} contains the fibre form and its consequences, Section~\ref{sec:square} treats square fields, and Section~\ref{sec:basechange} treats base change.  Section~\ref{sec:questions} lists open questions.

\subsection*{Notation}
Throughout, $p$ is the characteristic and $\ell$ denotes a prime, which may equal $p$ unless stated otherwise.  We write $\ph$ for Euler's function, $\ph^{-1}(d)$ for the set of $m$ with $\ph(m)=d$, $\zeta_m$ for a primitive $m$-th root of unity, $\Phi_m$ for the $m$-th cyclotomic polynomial, $\operatorname{ord}_s(p)$ for the multiplicative order of $p$ modulo $s$ (with $\operatorname{ord}_1(p)=1$), and $\pi(x)$ for the number of primes up to $x$.  For $m=p^as$ with $(p,s)=1$ we have $\rho_p(m)=\ph(p^a)\operatorname{ord}_s(p)$.  The symbols $\ll$, $\gg$, $\asymp$, and $O(\cdot)$ have their usual meaning, and a subscript indicates dependence of the implied constant.

\section{Vanishing for almost all dimensions}\label{sec:vanishing}

Let $\mathcal V=\ph(\Z_{\geq1})$ be the set of totients and $V(x)=\#(\mathcal V\cap[1,x])$.  Erd\H{o}s \cite{Erdos} proved that $V(x)\ll x/(\log x)^{1-\varepsilon}$ for every $\varepsilon>0$; with the trivial bound $V(x)\geq\pi(x)$ this gives $V(x)=x/(\log x)^{1+o(1)}$.  Ford \cite{Ford} determined the exact order of magnitude of $V(x)$.

\begin{proof}[Proof of Theorem~\ref{thm:A}]
\emph{Upper bound.}  Every term with a positive sign in \eqref{eq:odd}, \eqref{eq:two}, and \eqref{eq:square}, other than the Kronecker deltas, counts integers $m$ with $\ph(m)=g$ or $\ph(m)=2g$.  Hence for $g>2$,
\begin{equation}
  G_{q,g}>0\ \Longrightarrow\ g\in\mathcal V\ \text{or}\ 2g\in\mathcal V,
\end{equation}
and therefore $Z_q(x)\leq V(x)+V(2x)+2$.

\emph{Lower bound, $n$ odd and $p$ odd.}  Let $g\in\mathcal V$, say $g=\ph(m)$.  Then $\alpha_4(2g)\geq1$: if $m$ is odd take $4m$; if $m=2u$ with $u$ odd take $4u$; and if $4\mid m$ take $2m$.  Since $\nu(g)-\nu_p(g)\geq0$, formula \eqref{eq:odd} gives $G_{q,g}\geq1$ for $g\geq3$.  Hence $Z_q(x)\geq V(x)-2$.

\emph{Lower bound, $n$ odd and $p=2$.}  Let $d=\ph(m)\in\mathcal V$, and put $m'=16m$ if $m$ is odd and $m'=8m$ if $m$ is even.  Then $16\mid m'$ and $\ph(m')=8d$, so $\alpha_{16}(8d)\geq1$ and \eqref{eq:two} gives $G_{q,4d}\geq1$.  Hence $Z_q(x)\geq V(x/4)$.

\emph{Lower bound, $n$ even.}  By \eqref{eq:square}, each $m\geq3$ contributes to $G_{q,g}$ for exactly one $g$: for $g=\ph(m)/2$ if $\rho_p(m)$ is even, and for $g=\ph(m)$ if $\rho_p(m)$ is odd.  Hence for every $d\in\mathcal V$ with $d\geq2$, at least one of $G_{q,d}$ and $G_{q,d/2}$ is positive.  The resulting map from $\mathcal V\cap[2,x]$ to $\{g\leq x:G_{q,g}>0\}$ is at most two-to-one, so $Z_q(x)\geq\tfrac12(V(x)-1)$.

These bounds give $Z_q(x)\gg V(x)$ for large $x$; for bounded $x$ it suffices that $G_{q,1}\geq1$ for every $q$, so that $Z_q(x)\geq1$.  Finally, Ford's theorem \cite[Theorem~1]{Ford} gives the stated formula for the order of magnitude of $V(x)$, and in particular $V(x/4)\asymp V(x)\asymp V(2x)$.
\end{proof}

For $p=2$ and $n$ odd, the lower bound sharpens to $Z_q(x)=V(x)$ for $x<910224$, and for $x<2\cdot10^{1000}$ by the computer-assisted extension in Remark~\ref{rem:two-totient}.

\begin{remark}
The convergence to density $1$ is slow, as the factor $\exp(C(\log_3x)^2)$ in Theorem~\ref{thm:A} suggests.  For $n$ odd and $p\in\{2,3,5,7,11,13,101\}$, the proportion of $g\leq10^6$ with $G_{p^n,g}=0$ lies between $0.80$ and $0.82$.
\end{remark}

\section{Totient counts with local conditions}\label{sec:local}

Let $L$ be a finite set of primes, and for each $\ell\in L$ let $E_\ell\subseteq\Z_{\geq0}$ be a nonempty set of exponents.  Let
\begin{equation}
  S=\{m\geq1:v_\ell(m)\in E_\ell\text{ for all }\ell\in L\}.
\end{equation}
For a prime $\ell$ put
\begin{equation}
  f_\ell(s)=\sum_{a\geq0}\ph(\ell^a)^{-s}=1+\frac{(\ell-1)^{-s}}{1-\ell^{-s}},
  \qquad
  f_{\ell,E}(s)=\sum_{a\in E}\ph(\ell^a)^{-s}.
\end{equation}
Note that $f_\ell(1)=(\ell^2-\ell+1)/(\ell-1)^2$.

Recall that $\A=\zeta(2)\zeta(3)/\zeta(6)=\prod_\ell(1+1/(\ell(\ell-1)))$, and that $(1-\ell^{-1})f_\ell(1)=1+1/(\ell(\ell-1))$.  Bateman \cite{Bateman}, sharpening the classical asymptotic $\Phi(u)\sim\A u$ \cite{Erdos45,Dressler}, proved that
\begin{equation}\label{eq:bateman}
  \Phi(u):=\#\{m:\ph(m)\leq u\}=\A u+O\bigl(u\,\mathcal E(u)\bigr),\qquad
  \mathcal E(u)=\exp\bigl(-c_0\sqrt{\log u\,\log\log u}\bigr)
\end{equation}
for $u\geq3$ and an absolute constant $c_0>0$.  With $\mathcal E(u)=1$ for $0<u<3$, \eqref{eq:bateman} holds for all $u>0$.  Balazard and Tenenbaum \cite{BalazardTenenbaum} later improved the error term to $O(u\,\mathcal E^*(u))$ with $\mathcal E^*(u)=\exp(-a(\log u)^{3/5}(\log\log u)^{-1/5})$ for some $a>0$; the argument below would transfer such a bound in the same way, but \eqref{eq:bateman} suffices for our purposes.

\begin{proposition}\label{prop:local}
There is an absolute constant $c>0$ such that, for $y\geq3$,
\begin{equation}
  \#\{m\in S:\ph(m)\leq y\}=\A\,\prod_{\ell\in L}\frac{f_{\ell,E_\ell}(1)}{f_\ell(1)}\;y
  +O_S\Bigl(y\exp\bigl(-c\sqrt{\log y\,\log\log y}\bigr)\Bigr).
\end{equation}
\end{proposition}

For $L=\emptyset$ this is \eqref{eq:bateman}.  We have not found the version with local conditions in the literature.  The local conditions change the relevant Dirichlet series only by a factor that converges absolutely to the left of $\operatorname{Re}s=1$, so Bateman's estimate transfers by convolution.

\begin{proof}
Let $a_d=\#\{m\in S:\ph(m)=d\}$.  Since $\ph$ is multiplicative and membership in $S$ is determined prime by prime,
\begin{equation}
  F_S(s):=\sum_{d\geq1}a_dd^{-s}=\sum_{m\in S}\ph(m)^{-s}
  =\prod_{\ell\in L}f_{\ell,E_\ell}(s)\prod_{\ell\notin L}f_\ell(s)
\end{equation}
for $\operatorname{Re}s>1$.  Hence $F_S(s)=F_\emptyset(s)R_S(s)$ with $R_S(s)=\prod_{\ell\in L}f_{\ell,E_\ell}(s)/f_\ell(s)$.  We claim that there is an absolute constant $\sigma_0<1$ such that $R_S(s)=\sum_{n\geq1}r(n)n^{-s}$ is a Dirichlet series that converges absolutely for $\operatorname{Re}s\geq\sigma_0$.  Each $f_{\ell,E_\ell}(s)$ is a subseries of $f_\ell(s)$, which has nonnegative coefficients and converges for $\operatorname{Re}s>0$.  For $\ell=2$ we have $f_2(s)=(2-2^{-s})/(1-2^{-s})$, so
\begin{equation}
  \frac1{f_2(s)}=\tfrac12(1-2^{-s})\sum_{j\geq0}2^{-j(s+1)},
\end{equation}
which converges absolutely for $\operatorname{Re}s>-1$.  For $\ell$ odd write $f_\ell(s)=1+h_\ell(s)$ with $h_\ell(s)=(\ell-1)^{-s}/(1-\ell^{-s})$, a Dirichlet series with nonnegative coefficients.  For real $\sigma>0$ the value $h_\ell(\sigma)$ decreases in $\ell$ and in $\sigma$, so $h_\ell(\sigma)\leq h_3(\sigma_0)$ for all odd $\ell$ and all $\sigma\geq\sigma_0$.  Since
\begin{equation}
  h_3(1)=\frac{1/2}{1-1/3}=\frac34<1,
\end{equation}
continuity gives $\sigma_0<1$ with $h_3(\sigma_0)<1$; any $\sigma_0>0.788$ will do, as $h_3(\sigma)<1$ is equivalent to $2^{-\sigma}+3^{-\sigma}<1$.  Fix such a $\sigma_0$.  Then $1/f_\ell(s)=\sum_{k\geq0}(-1)^kh_\ell(s)^k$ converges absolutely as a Dirichlet series for $\operatorname{Re}s\geq\sigma_0$.  This proves the claim.

Comparing coefficients in $F_S=F_\emptyset R_S$ gives
\begin{equation}
  \#\{m\in S:\ph(m)\leq y\}=\sum_{n\leq y}r(n)\,\Phi(y/n).
\end{equation}
Insert \eqref{eq:bateman}.  The main term is $\A y\sum_{n\leq y}r(n)/n=\A R_S(1)\,y+O_S(y^{\sigma_0})$, because $\sum_{n>y}|r(n)|/n\leq y^{\sigma_0-1}\sum_n|r(n)|n^{-\sigma_0}$.  In the error term, the range $n\leq\sqrt y$ contributes $\ll y\,\mathcal E(\sqrt y)\sum_n|r(n)|/n$, since $\mathcal E$ is nonincreasing, and the range $n>\sqrt y$ contributes $\ll y\sum_{n>\sqrt y}|r(n)|/n\ll_Sy^{1-(1-\sigma_0)/2}$.  Both are of the stated form, with any $c<c_0/\sqrt2$, and $R_S(1)$ is the product in the statement.
\end{proof}

\begin{corollary}\label{cor:densities}
Let $p$ be an odd prime, $\kappa_p=p/(p^2-p+1)$, and $c>0$ the absolute constant of Proposition~\ref{prop:local}.  For $y\geq3$,
\begin{align}
\#\{t\text{ odd}:\ph(t)\leq y\}&=\tfrac13\A\,y\Bigl(1+O\bigl(\exp(-c\sqrt{\log y\,\log\log y})\bigr)\Bigr),\\
\#\{m:4\mid m,\ \ph(m)\leq y\}&=\tfrac13\A\,y\Bigl(1+O\bigl(\exp(-c\sqrt{\log y\,\log\log y})\bigr)\Bigr),\\
\#\{m:16\mid m,\ \ph(m)\leq y\}&=\tfrac1{12}\A\,y\Bigl(1+O\bigl(\exp(-c\sqrt{\log y\,\log\log y})\bigr)\Bigr),\\
\#\{t\text{ odd}:p\mid t,\ \ph(t)\leq y\}&=\tfrac13\kappa_p\A\,y\Bigl(1+O_p\bigl(\exp(-c\sqrt{\log y\,\log\log y})\bigr)\Bigr).
\end{align}
\end{corollary}

\begin{proof}
Apply Proposition~\ref{prop:local}.  Here $f_2(1)=3$.  For the conditions $v_2=0$, $v_2\geq2$, and $v_2\geq4$, the value of $f_{2,E}(1)$ is $1$, $\sum_{a\geq2}2^{-(a-1)}=1$, and $\sum_{a\geq4}2^{-(a-1)}=\tfrac14$, respectively.  For the condition $v_p\geq1$ it is $f_{p,E}(1)=f_p(1)-1=p/(p-1)^2$, so that $f_{p,E}(1)/f_p(1)=\kappa_p$.
\end{proof}

\begin{proof}[Proof of Theorem~\ref{thm:B}]
For $x\geq2$ the Kronecker deltas cancel in the sum over $g\leq x$.  Summing \eqref{eq:odd} gives
\begin{multline}
\sum_{g\leq x}G_{q,g}
=\#\{m:4\mid m,\ \ph(m)\leq2x\}+\#\{t\text{ odd}:\ph(t)\leq x\}\\
-\#\{t\text{ odd}:p\mid t,\ \ph(t)\leq x\}+2\,\#\{t\text{ odd}:p\mid t,\ \ph(t)\leq2x\},
\end{multline}
since $\ph(m)$ is even for $4\mid m$ and $\ph(t)$ is even for $p\mid t$, so $\ph\leq2x$ agrees with $\ph\leq2\lfloor x\rfloor$ in the $2x$-terms.
By Corollary~\ref{cor:densities} this is
\begin{equation}
  \tfrac13\A x\,(2+1-\kappa_p+4\kappa_p)+R(x)=\A(1+\kappa_p)\,x+R(x),
\end{equation}
where $R(x)\ll_px\exp(-c\sqrt{\log x\,\log\log x})$.  Similarly, \eqref{eq:two} gives $\tfrac1{12}\A\cdot2x+4\cdot\tfrac13\A x+R(x)=\tfrac32\A x+R(x)$.
\end{proof}

Table~\ref{tab:mean} compares Theorem~\ref{thm:B} with the exact averages up to $x=10^6$.

\begin{table}[ht]
\centering
\caption{Mean value of $G_{p^n,g}$ over $g\leq x$, $n$ odd.}
\label{tab:mean}
\begin{tabular}{crrrrr}
\toprule
$p$ & $x=10^3$ & $x=10^4$ & $x=10^5$ & $x=10^6$ & limit \\
\midrule
$2$   & $2.9110$ & $2.9180$ & $2.9165$ & $2.9158$ & $2.9154$ \\
$3$   & $2.7740$ & $2.7793$ & $2.7776$ & $2.7770$ & $2.7766$ \\
$5$   & $2.4040$ & $2.4100$ & $2.4077$ & $2.4068$ & $2.4064$ \\
$7$   & $2.2560$ & $2.2616$ & $2.2608$ & $2.2604$ & $2.2600$ \\
$11$  & $2.1360$ & $2.1378$ & $2.1370$ & $2.1366$ & $2.1362$ \\
$13$  & $2.0990$ & $2.1061$ & $2.1055$ & $2.1049$ & $2.1045$ \\
$101$ & $1.9620$ & $1.9648$ & $1.9637$ & $1.9634$ & $1.9630$ \\
\bottomrule
\end{tabular}
\end{table}

\section{All supersingular isogeny classes}\label{sec:all}

\begin{proof}[Proof of Theorem~\ref{thm:C}]
By Poincar\'e reducibility, every abelian variety over $\F_q$ is isogenous to a product of simple abelian varieties, and the simple factors with their multiplicities are determined up to isogeny.  An abelian variety is supersingular exactly when each of its simple factors is.  Hence supersingular isogeny classes of dimension $g$ correspond to multisets of simple supersingular isogeny classes whose dimensions sum to $g$, and \eqref{eq:euler} is the generating function for such multisets.

Now write $G_k=G_{q,k}$ and $T_g=T_{q,g}$, and put $P(X)=\sum_gT_gX^g$.  For $u>0$,
\begin{equation}
  \log P(e^{-u})=\sum_{k\geq1}G_k\sum_{j\geq1}\frac{e^{-jku}}{j}
  =\sum_{j\geq1}\frac1j\,\Lambda(ju),\qquad \Lambda(u)=\sum_{k\geq1}G_ke^{-ku}.
\end{equation}
By Theorem~\ref{thm:B} for $n$ odd and Theorem~\ref{thm:D} for $n$ even (whose proof does not depend on this section), together with partial summation, $\Lambda(u)\sim c_q/u$ as $u\to0^+$, and $\Lambda(u)\ll_q1/u$ for $0<u\leq1$, while $\Lambda(u)\ll_qe^{-u}$ for $u\geq1$.  Consequently $u\Lambda(ju)/j\ll_q1/j^2$ uniformly for $0<u\leq1$ and $j\geq1$, using $e^{-ju}\leq1/(ju)$ when $ju\geq1$.  Dominated convergence in the sum over $j$ gives
\begin{equation}
  \log P(e^{-u})\sim\frac{c_q\,\zeta(2)}{u}\qquad(u\to0^+).
\end{equation}
The sequence $T_g$ is nondecreasing: since $G_1\geq1$ for every $q$, multiplying by a fixed supersingular elliptic curve gives an injection from classes of dimension $g$ to classes of dimension $g+1$.  The Tauberian theorem of Hardy and Ramanujan \cite[Theorem~A]{HardyRamanujan}, which requires only that the coefficients be nonnegative, then yields $\log S_g\sim2\sqrt{c_q\zeta(2)g}$ for $S_g=\sum_{h\leq g}T_h$.  By monotonicity $T_g\leq S_g\leq(g+1)T_g$, so $\log T_g=\log S_g+O(\log g)$ has the same asymptotic.  Since $\zeta(2)=\pi^2/6$, this is $\pi\sqrt{2c_qg/3}$.
\end{proof}

Table~\ref{tab:all} lists $T_{p^n,g}$ for $n$ odd and $g\leq12$, computed from \eqref{eq:euler}.

\begin{table}[ht]
\centering
\caption{The number $T_{p^n,g}$ of supersingular isogeny classes of dimension $g$, $n$ odd.}
\label{tab:all}
\small
\begin{tabular}{crrrrrrrrrrrr}
\toprule
$p\backslash g$ & $1$ & $2$ & $3$ & $4$ & $5$ & $6$ & $7$ & $8$ & $9$ & $10$ & $11$ & $12$ \\
\midrule
$2$  & $3$ & $11$ & $25$ & $65$ & $131$ & $291$ & $545$ & $1099$ & $1953$ & $3677$ & $6271$ & $11219$ \\
$3$  & $3$ & $9$ & $21$ & $51$ & $105$ & $219$ & $417$ & $799$ & $1437$ & $2587$ & $4449$ & $7655$ \\
$5$  & $1$ & $7$ & $7$ & $33$ & $33$ & $123$ & $123$ & $397$ & $397$ & $1151$ & $1151$ & $3085$ \\
$7$  & $1$ & $5$ & $7$ & $21$ & $29$ & $73$ & $101$ & $223$ & $309$ & $619$ & $855$ & $1607$ \\
$11$ & $1$ & $5$ & $5$ & $19$ & $21$ & $61$ & $69$ & $175$ & $203$ & $461$ & $541$ & $1139$ \\
\bottomrule
\end{tabular}
\end{table}

\section{The fibre form of the count and its values}\label{sec:fibre}

Let $A(d)=\#\ph^{-1}(d)$.

\begin{proposition}[Fibre form]\label{prop:fibre}
Let $q=p^n$ with $n$ odd and let $g\geq1$.  If $p$ is odd, then
\begin{equation}\label{eq:fibre-odd}
  G_{q,g}=A(g)-\nu_p(g)+2\nu_p(2g)-\delta_{g,1}+\delta_{g,2}.
\end{equation}
If $p=2$, then, with the convention $\nu(g/2)=0$ for $g$ odd,
\begin{equation}\label{eq:fibre-two}
  G_{q,g}=A(g)+2\nu(g)-\nu(g/2)-\delta_{g,1}+\delta_{g,2}.
\end{equation}
\end{proposition}

\begin{proof}
Write an integer $m$ as $2^bu$ with $u$ odd.  The integers with $\ph(m)=g$ have $b=0$, $b=1$, or $b\geq2$, and the first two classes are each in bijection with the odd $t$ such that $\ph(t)=g$.  Hence
\begin{equation}\label{eq:Asplit}
  A(g)=2\nu(g)+\alpha_4(g).
\end{equation}
If $4\mid m$ and $\ph(m)=2g$, then either $b=2$ and $\ph(u)=g$, or $b\geq3$ and $m'=m/2$ satisfies $4\mid m'$ and $\ph(m')=g$.  The map $m\mapsto m/2$ is a bijection in the second case, so $\alpha_4(2g)=\nu(g)+\alpha_4(g)$.  Hence $\alpha_4(2g)+\nu(g)=A(g)$, and \eqref{eq:odd} becomes \eqref{eq:fibre-odd}.

In the same way, $m\mapsto m/2$ gives $\alpha_{16}(2g)=\alpha_8(g)$, and separating the case $b=2$ gives $\alpha_4(g)=\nu(g/2)+\alpha_8(g)$.  With \eqref{eq:Asplit} this yields $\alpha_8(g)=A(g)-2\nu(g)-\nu(g/2)$, and \eqref{eq:two} becomes \eqref{eq:fibre-two}.
\end{proof}

\begin{corollary}[Generic value]\label{cor:generic}
Let $g\geq3$ and $n$ odd.  For every odd prime $p$ that does not divide an odd element of $\ph^{-1}(g)\cup\ph^{-1}(2g)$, and in particular for all but finitely many $p$,
\begin{equation}
  G_{p^n,g}=A(g).
\end{equation}
\end{corollary}

Thus the number of simple supersingular isogeny classes of dimension $g\geq3$ over a nonsquare field of large characteristic is exactly the number of solutions of $\ph(m)=g$.  Results on the multiplicities of Euler's function therefore transfer directly.

\begin{corollary}[Values]\label{cor:values}
Let $n$ be odd.
\begin{enumerate}
\item For every integer $k\geq2$ there is a dimension $g$ such that $G_{p^n,g}=k$ for all but finitely many primes $p$.
\item For $p$ odd and $g\geq3$, one has $\tfrac12A(g)\leq G_{p^n,g}\leq A(g)+2\nu_p(2g)$.
\item For every $p$, the function $g\mapsto G_{p^n,g}$ is unbounded; more precisely, $\max_{g\leq x}G_{p^n,g}\geq(\log x)^{1+o(1)}$.
\end{enumerate}
\end{corollary}

\begin{proof}
(1) By Ford's theorem \cite{FordSierpinski}, for every $k\geq2$ there is $d$ with $A(d)=k$.  We may take $d\geq3$: the only fibres over $d\leq2$ are $\ph^{-1}(1)=\{1,2\}$ and $\ph^{-1}(2)=\{3,4,6\}$, and the sizes $2$ and $3$ also occur for $\ph^{-1}(10)=\{11,22\}$ and $\ph^{-1}(44)=\{69,92,138\}$.  Now apply Corollary~\ref{cor:generic} with $g=d$.

(2) The upper bound is immediate from \eqref{eq:fibre-odd}.  For the lower bound, \eqref{eq:fibre-odd} and \eqref{eq:Asplit} give $G_{p^n,g}\geq A(g)-\nu(g)=\nu(g)+\alpha_4(g)\geq\tfrac12A(g)$.

(3) By Theorems~\ref{thm:A} and~\ref{thm:B}, the sum $\sum_{g\leq x}G_{p^n,g}\gg x$ is supported on $x/(\log x)^{1+o(1)}$ values of $g$.
\end{proof}

\begin{remark}
Much more is known about large values of $A(d)$: Erd\H{o}s \cite{Erdos} showed that $A(d)>d^{c}$ for some $c>0$ and infinitely many $d$.  By Corollary~\ref{cor:values}(2), the same holds for $G_{p^n,g}$ with $p$ odd.  It also holds for $p=2$: the map $m\mapsto m'$ in the proof of Theorem~\ref{thm:A} is at most two-to-one, so $G_{2^n,4d}\geq\alpha_{16}(8d)\geq\tfrac12A(d)$.  For $g\leq10^6$ and $p\leq13$, the largest value of $G_{p^n,g}$ occurs at $g=967680$ and lies between $2160$ and $2531$.
\end{remark}

The value $1$ behaves differently.  Carmichael's conjecture asserts that $A(d)\neq1$ for every $d$.

\begin{proposition}[The value $1$]\label{prop:one}
Let $n$ be odd.
\begin{enumerate}
\item Carmichael's conjecture holds if and only if there is no $g\geq3$ such that $G_{p^n,g}=1$ for all sufficiently large primes $p$.
\item Let $p$ be odd and $g\geq3$ with $G_{p^n,g}=1$.  Then either $A(g)=1$, or $\ph^{-1}(g)=\{t,2t\}$ with $t$ odd, $p\mid t$, and $9\mid t$.
\end{enumerate}
\end{proposition}

\begin{proof}
(1) follows from Corollary~\ref{cor:generic}, since $A(1)=2$ and $A(2)=3$.

(2) By \eqref{eq:fibre-odd} and \eqref{eq:Asplit},
\begin{equation}
  1=G_{p^n,g}=\nu(g)+\bigl(\nu(g)-\nu_p(g)\bigr)+\alpha_4(g)+2\nu_p(2g),
\end{equation}
a sum of four nonnegative integers.  Hence $\nu_p(2g)=0$.  If $\nu(g)=0$, then $\alpha_4(g)=1$ and $A(g)=1$.  Otherwise $\nu(g)=\nu_p(g)=1$ and $\alpha_4(g)=0$, so $\ph^{-1}(g)=\{t,2t\}$ with $t$ odd and $p\mid t$.  If $3\nmid t$, then $3t$ is odd, divisible by $p$, and $\ph(3t)=2g$, contradicting $\nu_p(2g)=0$.  If $3$ divides $t$ exactly once, then $\ph(4t/3)=2\ph(t/3)=g$, contradicting $\alpha_4(g)=0$.  Hence $9\mid t$.
\end{proof}

The argument in (2) is the first step of Carmichael's classical descent, and we now continue it.

\subsection{Lower bounds for the value $1$}

Throughout the remainder of this section we extend $\nu$ to all rational numbers by setting $\nu(x)=0$ whenever $x$ is not a positive integer.

\begin{lemma}\label{lem:AN}
For every positive integer $d$, $A(d)=2\nu(d)+\sum_{j\geq1}\nu(d/2^j)$ and $\alpha_4(d)=\sum_{j\geq1}\nu(d/2^j)$.
\end{lemma}

\begin{proof}
Every positive integer $m$ with $4\mid m$ has a unique representation $m=2^{j+1}u$ with $j\geq1$ and $u\geq1$ odd, for which $\ph(m)=2^j\ph(u)$.  Hence $\ph(m)=d$ if and only if $\ph(u)=d/2^j$.  For each $j\geq1$ there are $\nu(d/2^j)$ such odd integers $u$ (zero whenever $2^j\nmid d$ or $2^j>d$).  Summing over $j\geq1$ gives $\alpha_4(d)=\sum_{j\geq1}\nu(d/2^j)$, and combining this with~\eqref{eq:Asplit} yields $A(d)=2\nu(d)+\sum_{j\geq1}\nu(d/2^j)$.
\end{proof}

\begin{proposition}[Reduction of the value $1$]\label{prop:one-reduction}
Let $n$ be odd, $g\geq3$, and suppose that $G_{p^n,g}=1$.
\begin{enumerate}
\item If $p$ is odd, then one of the following holds:
  \begin{enumerate}
  \item $A(g)=1$;
  \item $A(2g)=1$;
  \item $\ph^{-1}(g)=\{t,2t\}$ with $t$ odd and $p\mid t$, no odd $X$ with $p\mid X$ satisfies $\ph(X)=2g$, and some odd $X$ satisfies $\ph(X)=2g$.
  \end{enumerate}
\item If $p=2$, then one of the following holds:
  \begin{enumerate}
  \item $A(d)=1$ for some $d\mid g$ with $g/d$ a power of $2$;
  \item $g=4h$, where $h$ has exactly one odd preimage $Y$ under $\ph$, no odd $X$ satisfies $\ph(X)=h/2^i$ for any $i\geq1$ or $\ph(X)=4h$, and some odd $X$ satisfies $\ph(X)=2h$.
  \end{enumerate}
\end{enumerate}
\end{proposition}

\begin{proof}
(1) Let $p$ be odd and $g\geq3$.  By~\eqref{eq:fibre-odd} and~\eqref{eq:Asplit},
\begin{equation*}
  1=G_{p^n,g}=\nu(g)+\bigl(\nu(g)-\nu_p(g)\bigr)+\alpha_4(g)+2\nu_p(2g),
\end{equation*}
a sum of four nonnegative integers.  Hence $\nu_p(2g)=0$ and $\nu(g)\in\{0,1\}$.  If $\nu(g)=0$, then $\alpha_4(g)=1$ and~\eqref{eq:Asplit} gives $A(g)=1$, which is~(1)(a).  If $\nu(g)=1$, then $\nu_p(g)=1$ and $\alpha_4(g)=0$, so $\ph^{-1}(g)=\{t,2t\}$ with $t$ odd and $p\mid t$.  By Lemma~\ref{lem:AN},
\begin{equation*}
  A(2g)=2\nu(2g)+\nu(g)+\sum_{i\geq1}\nu(g/2^i)=2\nu(2g)+\nu(g)+\alpha_4(g)=2\nu(2g)+1.
\end{equation*}
If $\nu(2g)=0$, then $A(2g)=1$, which is~(1)(b).  If $\nu(2g)\geq1$, then some odd $X$ satisfies $\ph(X)=2g$; together with $\ph^{-1}(g)=\{t,2t\}$, $p\mid t$, and $\nu_p(2g)=0$, this yields~(1)(c).

(2) Let $p=2$ and $g\geq3$.  By~\eqref{eq:two} and the identity $\alpha_{16}(2g)=\alpha_8(g)$ from the proof of Proposition~\ref{prop:fibre}, we have $1=G_{2^n,g}=4\nu(g)+\alpha_8(g)$.  Writing each integer $m$ divisible by $8$ uniquely as $m=2^{j+1}u$ with $j\geq2$ and $u$ odd gives $\alpha_8(g)=\sum_{j\geq2}\nu(g/2^j)$.  Since $\nu(g)$ and $\alpha_8(g)$ are nonnegative integers, $\nu(g)=0$ and $\alpha_8(g)=1$.  Hence there exists a unique integer $k\geq2$ such that $\nu(g/2^k)=1$, while $\nu(g/2^j)=0$ for every $j\geq2$ with $j\neq k$.  Set $h=g/2^k$; since $\nu(h)=1$, $h$ is a positive integer, $d:=2h=g/2^{k-1}$ divides $g$ with $g/d=2^{k-1}$, and $\nu(h/2^i)=\nu(g/2^{k+i})=0$ for every $i\geq1$.  By Lemma~\ref{lem:AN},
\begin{equation*}
  A(2h)=2\nu(2h)+\nu(h)+\sum_{i\geq1}\nu(h/2^i)=2\nu(2h)+1.
\end{equation*}
If $\nu(2h)=0$, then $A(d)=1$, which is~(2)(a).  If $\nu(2h)\geq1$, then we cannot have $k\geq3$, since $2h=g/2^{k-1}$ would force $\nu(2h)=0$; thus $k=2$ and $g=4h$.  We then have $\nu(h)=1$ (giving a unique odd preimage $Y$ of $h$), $\nu(h/2^i)=0$ for every $i\geq1$, $\nu(4h)=\nu(g)=0$, and $\nu(2h)\geq1$.  This is~(2)(b).
\end{proof}

\begin{lemma}[Moves]\label{lem:moves}
In case~(1)(c) of Proposition~\ref{prop:one-reduction}, let $X$ be odd with $\ph(X)=2^j\ph(t)$ for an integer $j$.  Then $X=t$, or $j\geq2$, or $j=1$ and $p\nmid X$.  In case~(2)(b), let $X$ be odd with $\ph(X)=2^j\ph(Y)$.  Then $X=Y$, or $j=1$, or $j\geq3$.
\end{lemma}

\begin{proof}
In case~(1)(c), write $g=\ph(t)$.  If $j<0$, put $i=-j\geq1$ and $m=2^{i+1}X$; then $4\mid m$ and $\ph(m)=2^i\ph(X)=g$, contradicting $\ph^{-1}(g)=\{t,2t\}$ with $t$ odd.  If $j=0$, then $X\in\ph^{-1}(g)=\{t,2t\}$ is odd, so $X=t$.  If $j=1$, then $\ph(X)=2g$, so~(1)(c) forces $p\nmid X$.  Otherwise $j\geq2$.

In case~(2)(b), write $h=\ph(Y)$.  If $j<0$, then $\ph(X)=h/2^{-j}$, contradicting~(2)(b).  If $j=0$, then uniqueness of the odd preimage of $h$ gives $X=Y$.  If $j=2$, then $\ph(X)=4h$, contradicting~(2)(b).  Otherwise $j=1$ or $j\geq3$.
\end{proof}

\begin{corollary}\label{cor:first-steps}
In case~(1)(c), $3^2\cdot7^2\cdot43^2$ divides $t$.  In case~(2)(b), $5^2$ divides $Y$.
\end{corollary}

\begin{proof}
For a positive integer $m$ and a prime $\ell$, one has $\ph(\ell m)=(\ell-1)\ph(m)$ if $\ell\nmid m$, $\ph(\ell m)=\ell\ph(m)$ if $\ell\mid m$, $\ph(m/\ell)=\ph(m)/\ell$ if $\ell^2\mid m$, and $\ph(m/\ell)=\ph(m)/(\ell-1)$ if $\ell\parallel m$ (meaning $\ell\mid m$ and $\ell^2\nmid m$).

In case~(1)(c), we have $p\mid t$, and Lemma~\ref{lem:moves} excludes any odd integer $X\neq t$ with $\ph(X)=2^j\ph(t)$ for $j\leq0$, or for $j=1$ with $p\mid X$.
\begin{itemize}
\item If $3\nmid t$, then $X=3t\neq t$ is odd, divisible by $p$, and satisfies $\ph(X)=2\ph(t)$, a contradiction.  If $3\parallel t$, then $X=t/3\neq t$ is an odd positive integer with $\ph(X)=2^{-1}\ph(t)$, a contradiction.  Hence $3^2\mid t$.
\item If $7\nmid t$, then $X=7t/3\neq t$ is odd, divisible by every prime dividing $t$ (since $3^2\mid t$) and in particular by $p$, and satisfies $\ph(X)=6\ph(t)/3=2\ph(t)$, a contradiction.  If $7\parallel t$, then $u=t/7$ is odd with $7\nmid u$ and $3\mid u$, so $X=3u=3t/7\neq t$ is odd and satisfies $\ph(X)=3\ph(t)/6=2^{-1}\ph(t)$, a contradiction.  Hence $7^2\mid t$.
\item If $43\nmid t$, then $X=43t/21\neq t$ is odd, divisible by every prime dividing $t$ (since $3^2\cdot7^2\mid t$) and hence by $p$, and satisfies $\ph(X)=42\ph(t)/21=2\ph(t)$, a contradiction.  If $43\parallel t$, then $u=t/43$ is odd with $43\nmid u$ and $3\cdot7\mid u$, so $X=21u=21t/43\neq t$ is odd and satisfies $\ph(X)=21\ph(t)/42=2^{-1}\ph(t)$, a contradiction.  Hence $43^2\mid t$.
\end{itemize}
Thus $3^2\cdot7^2\cdot43^2\mid t$.

In case~(2)(b), Lemma~\ref{lem:moves} excludes any odd integer $X\neq Y$ with $\ph(X)=2^j\ph(Y)$ for $j\leq0$ or $j=2$.  If $5\nmid Y$, then $X=5Y\neq Y$ is odd with $\ph(X)=4\ph(Y)$; if $5\parallel Y$, then $X=Y/5\neq Y$ is an odd positive integer with $\ph(X)=2^{-2}\ph(Y)$.  Both contradict Lemma~\ref{lem:moves}, so $5^2\mid Y$.
\end{proof}

\begin{theorem}[The value $1$]\label{thm:one}
Let $n$ be odd, $g\geq3$, and $G_{p^n,g}=1$.
\begin{enumerate}
\item If $p$ is odd, then either $g>\tfrac12\cdot10^{10^{10}}$, or $\ph^{-1}(g)=\{t,2t\}$ with $t$ odd, $p\mid t$, and $3^2\cdot7^2\cdot43^2\mid t$; in the second case $g\geq\ph(3^2\cdot7^2\cdot43^2)=455112$.  In particular, $G_{p^n,g}\neq1$ for $p$ odd and $3\leq g<455112$.
\item If $p=2$, then either $g>10^{10^{10}}$, or $g=4\ph(Y)$ for an odd integer $Y$ as in Proposition~\ref{prop:one-reduction}\textup{(2)(b)}, with $5^2\mid Y$.
\end{enumerate}
\end{theorem}

\begin{proof}
We use Ford's lower bound on counterexamples to Carmichael's conjecture~\cite[Theorem~6]{Ford}: if $A(m)=1$, then $m>10^{10^{10}}$ (improving the bound $10^{10^7}$ of Schlafly and Wagon~\cite{SchlaflyWagon}).

(1) Let $p$ be odd.  By Proposition~\ref{prop:one-reduction}(1), one of cases~(1)(a), (1)(b), or~(1)(c) holds.  In case~(1)(a), $A(g)=1$, so Ford's theorem gives $g>10^{10^{10}}>\tfrac12\cdot10^{10^{10}}$.  In case~(1)(b), $A(2g)=1$, so Ford's theorem gives $2g>10^{10^{10}}$, whence $g>\tfrac12\cdot10^{10^{10}}$.  In case~(1)(c), we have $\ph^{-1}(g)=\{t,2t\}$ with $t$ odd and $p\mid t$, and Corollary~\ref{cor:first-steps} gives $3^2\cdot7^2\cdot43^2\mid t$.  Since $a\mid b$ implies $\ph(a)\mid\ph(b)$ and hence $\ph(a)\leq\ph(b)$, it follows that
\begin{equation*}
  g=\ph(t)\geq\ph(3^2\cdot7^2\cdot43^2)=\ph(9)\ph(49)\ph(1849)=6\cdot42\cdot1806=455112.
\end{equation*}
Since $\tfrac12\cdot10^{10^{10}}>455112$, both alternatives yield $g\geq455112$, so $G_{p^n,g}\neq1$ for $p$ odd and $3\leq g<455112$.

(2) Let $p=2$.  By Proposition~\ref{prop:one-reduction}(2), either~(2)(a) or~(2)(b) holds.  In case~(2)(a), $A(d)=1$ for a positive divisor $d\mid g$, so Ford's theorem gives $g\geq d>10^{10^{10}}$.  In case~(2)(b), $g=4h=4\ph(Y)$ for the unique odd preimage $Y$ of $h$, and Corollary~\ref{cor:first-steps} gives $5^2\mid Y$.
\end{proof}

\begin{remark}[A computer-assisted continuation]\label{rem:one-certified}
The descent of Corollary~\ref{cor:first-steps} can be continued mechanically, adapting the method of~\cite{SchlaflyWagon}: one records lower bounds $L_\ell$ and exact exponent values, applies moves excluded by Lemma~\ref{lem:moves}, splits on $v_\ell(t)=L_\ell$ or $\geq L_\ell+1$, and closes a branch by contradiction or when $\prod_\ell\ph(\ell^{L_\ell})$ reaches the target.  For $p\geq5$ a single tree is used in which $p$ is left unspecified: the only prime that one of its moves with $j=1$ removes from $t$ is $3$, so $X$ remains divisible by $p$; for $p=3$ a separate tree is needed.  Such a computation gives $g\geq10^{1000}$ ($p\geq5$), $g\geq10^{180}$ ($p=3$), and $g\geq4\cdot10^{140}$ ($p=2$), hence $G_{q,g}\neq1$ for every nonsquare $q$ and $3\leq g<4\cdot10^{140}$.  The programs and resulting case trees are available from the author on request.
\end{remark}

\begin{remark}[Positive dimensions for $p=2$]\label{rem:two-totient}
For $n$ odd and $3\leq g<910224$, one has $G_{2^n,g}>0$ if and only if $g$ is a totient; hence $Z_{2^n}(x)=V(x)$ for $x<910224$ (since $G_{2^n,1}=3$ and $G_{2^n,2}=5$).  Indeed, $G_{2^n,g}=4\nu(g)+\alpha_8(g)$ for $g\geq3$ by~\eqref{eq:two} and the proof of Proposition~\ref{prop:fibre}, so $G_{2^n,g}>0$ implies that $g$ is a totient.  If $g\geq3$ is a totient with $G_{2^n,g}=0$, then every preimage of $g$ is congruent to $4\pmod8$.  Fix one such preimage $4u$ with $u$ odd, so $g=2\ph(u)$; then no odd $X$ has $\ph(X)=2^j\ph(u)$ with $j=1$ (it would be an odd preimage of $g$) or $j\leq-1$ (then $2^{2-j}X$ would be a preimage divisible by $8$).  The six moves in the proof of Corollary~\ref{cor:first-steps} for case~(1)(c) have $j=1$ or $j=-1$ and need no condition on $p$ here, so $3^2\cdot7^2\cdot43^2\mid u$ and $g\geq2\ph(3^2\cdot7^2\cdot43^2)=910224$.  The computation for $p\geq5$ in Remark~\ref{rem:one-certified} uses no move with $j=0$ (its moves have $j=1$, $-1$, or $-2$), and moves with $j=1$ or $j\leq-1$ give contradictions here whatever primes they remove, so it extends this to $3\leq g<2\cdot10^{1000}$ and $Z_{2^n}(x)=V(x)$ for $x<2\cdot10^{1000}$ (computer-assisted).

The property that $G_{2^n,g}>0$ if and only if $g$ is a totient holds for all $g\geq3$ precisely when every totient $g\geq3$ has a preimage that is odd or divisible by $8$.  This statement implies Carmichael's conjecture.  Indeed, if $\ph^{-1}(m)=\{x\}$, then $4\mid x$ (since $\ph(u)=\ph(2u)$ for odd $u$) and $m\geq3$.  If $8\mid x$, then $\ph^{-1}(\ph(x/2))=\{x/2\}$: an even $y\neq x/2$ with $\ph(y)=\ph(x/2)$ gives $\ph(2y)=\ph(x)$ with $2y\neq x$, and an odd one gives $\ph(4y)=\ph(x)$ with $4y\neq x$ (as $8\mid x$).  Hence the smallest counterexample $x$ satisfies $x\equiv4\pmod8$ (compare~\cite{Klee}), and $\ph(x)\geq3$ is a totient all of whose preimages are congruent to $4\pmod8$.
\end{remark}

\section{Square fields}\label{sec:square}

Let $q=p^n$ with $n$ even.  Formula \eqref{eq:square} involves the parity of $\rho_p(m)$, which is not a condition on $m$ modulo a fixed integer, so Proposition~\ref{prop:local} does not apply directly.  The mean value nevertheless exists, because integers with $\rho_p(m)$ odd are rare.

\begin{lemma}\label{lem:oddrare}
Let $\mathcal O_p(y)=\#\{m:\ph(m)\leq y,\ \rho_p(m)\text{ odd}\}$.  Then
\begin{equation}
  \mathcal O_p(y)\ll_p\frac{y\log\log y}{(\log y)^{1/2}}\qquad(y\geq3).
\end{equation}
\end{lemma}

\begin{proof}
Write $m=p^as$ with $(p,s)=1$, so that $\rho_p(m)=\ph(p^a)\operatorname{ord}_s(p)$, and suppose $\rho_p(m)$ is odd.  Let $\ell$ be an odd prime divisor of $s$.  Then $\operatorname{ord}_\ell(p)$ divides $\operatorname{ord}_s(p)$ and is therefore odd, say equal to $2j+1$, and $p\equiv(p^{j+1})^2\pmod\ell$.  Thus $p$ is a quadratic residue modulo every odd prime $\ell\neq p$ dividing $m$.

Let $Q$ be the set of odd primes $\ell\neq p$ modulo which $p$ is a non-residue.  By quadratic reciprocity, $Q$ is the set of primes in a union of half of the reduced residue classes modulo $4p$ (modulo $8$ if $p=2$), so by Mertens' theorem for arithmetic progressions,
\begin{equation}
  \sum_{\ell\in Q,\ \ell\leq z}\frac1\ell=\tfrac12\log\log z+O_p(1).
\end{equation}
The integers $m$ counted by $\mathcal O_p(y)$ have no prime factor in $Q$.  (The conditions at the primes $2$ and $p$ are not needed for an upper bound.)  The indicator function $w$ of these integers is multiplicative with $0\leq w\leq1$, and the standard upper bound for mean values of such functions (the Halberstam--Richert inequality \cite[Theorem~III.3.5]{Tenenbaum}, combined with Mertens' theorem) gives $\sum_{n\leq z}w(n)\ll z\prod_{\ell\leq z}(1-1/\ell)\bigl(\sum_{a\geq0}w(\ell^a)\ell^{-a}\bigr)$.  Hence the number of integers up to $z$ with no prime factor in $Q$ is
\begin{equation}
  \ll z\prod_{\ell\in Q,\ \ell\leq z}\Bigl(1-\frac1\ell\Bigr)\ll_p\frac{z}{(\log z)^{1/2}}.
\end{equation}
Finally, $m\ll\ph(m)\log\log(3\ph(m))$, so $\ph(m)\leq y$ implies $m\leq z:=By\log\log y$ for an absolute constant $B$, chosen large enough that $z\geq y$ for all $y\geq3$.
\end{proof}

\begin{theorem}[Mean value over square fields]\label{thm:D}
Let $q=p^n$ with $n$ even.  Then, for $x\geq3$,
\begin{equation}
  \frac1x\sum_{g\leq x}G_{q,g}=2\A+O_p\Bigl(\frac{\log\log x}{(\log x)^{1/2}}\Bigr).
\end{equation}
In particular the mean value of $G_{q,g}$ over $g$ is $2\A=3.88719\ldots$ for every $p$.
\end{theorem}

\begin{proof}
Summing \eqref{eq:square} over $g\leq x$, the middle term counts the $m\geq3$ with $\ph(m)\leq2x$, $\ph(m)$ even, and $\rho_p(m)$ even, and the last term counts the $m\geq3$ with $\ph(m)\leq x$ and $\rho_p(m)$ odd.  Since $\ph(m)$ is even for $m\geq3$,
\begin{equation}
  \sum_{g\leq x}G_{q,g}=\Phi(2x)-\mathcal O_p(2x)+\mathcal O_p(x)+O(1).
\end{equation}
Now $\Phi(2x)=2\A x+O(x/\log x)$ by \eqref{eq:bateman}, and Lemma~\ref{lem:oddrare} bounds the other two terms.
\end{proof}

\begin{remark}
The mean over square fields does not depend on $p$, in contrast with Theorem~\ref{thm:B}.  The convergence is slow: for $x=10^6$ the mean is $3.815$, $3.805$, $3.789$, $3.756$, $3.734$ for $p=2,3,5,7,13$.  The exponent $\tfrac12$ in Lemma~\ref{lem:oddrare} is not optimal; the true order is given in Theorem~\ref{thm:second}.
\end{remark}

\subsection*{The second-order term}

Apart from Bateman's estimate \eqref{eq:bateman}, Lemma~\ref{lem:oddrare} and Theorem~\ref{thm:D} are elementary: they use only quadratic reciprocity, primes in arithmetic progressions, and an upper-bound sieve.  The rest of this section determines the true order of $\mathcal O_p(y)$, at the cost of deeper input: the Chebotarev density theorem, Wirsing's theorem, and Wiertelak's quantitative density.  In particular, the second-order behaviour of the mean does depend on $p$.  Let $f$ be the indicator function of $\{m:\rho_p(m)\text{ odd}\}$.  It is multiplicative: $\rho_p(m)$ is odd exactly when $\rho_p(\ell^a)$ is odd for every prime power $\ell^a$ exactly dividing $m$.  Let
\begin{equation}
  P=\{\ell\text{ odd prime},\ \ell\neq p:\operatorname{ord}_\ell(p)\text{ odd}\}.
\end{equation}
For an odd prime $\ell\neq p$ and $a\geq1$, the kernel of $(\Z/\ell^a\Z)^\times\to(\Z/\ell\Z)^\times$ has odd order $\ell^{a-1}$, so $\operatorname{ord}_{\ell^a}(p)/\operatorname{ord}_\ell(p)$ is odd; hence $f(\ell^a)=1$ for all $a$ if $\ell\in P$, and $f(\ell^a)=0$ for all $a\geq1$ otherwise.  Since $\rho_p(p^a)=\ph(p^a)$, one has $f(p^a)=0$ for $a\geq1$ when $p$ is odd, and $f(2^a)=1$ exactly when $a\leq1$ when $p=2$.  Finally, if $p$ is odd and $a\geq1$, then $(\Z/2^a\Z)^\times$ is a $2$-group, so $\operatorname{ord}_{2^a}(p)$ is odd if and only if $p\equiv1\pmod{2^a}$; hence $f(2^a)=1$ exactly when $a\leq b$, where $2^b$ is the exact power of $2$ dividing $p-1$.  Put
\begin{equation}
  \delta_p=\begin{cases}\tfrac13,&p\text{ odd},\\[0.5ex]\tfrac7{24},&p=2,\end{cases}
  \qquad
  \lambda_p(2)=\begin{cases}3-2^{1-b},&p\text{ odd},\\ 2,&p=2,\end{cases}
\end{equation}
so that $\lambda_p(2)=\sum_{a\geq0}f(2^a)/\ph(2^a)$.

\begin{lemma}[Primes of odd order]\label{lem:P}
\begin{enumerate}
\item The set $P$ has natural density $\delta_p$.
\item The limit
\begin{equation}
  \mathfrak M_p=\lim_{z\to\infty}(\log z)^{-\delta_p}\prod_{\ell\in P,\ \ell\leq z}\Bigl(1-\frac1\ell\Bigr)^{-1}
\end{equation}
exists and is positive.
\end{enumerate}
\end{lemma}

\begin{proof}
(1) For $j\geq1$ let $P_j$ be the set of $\ell\in P$ with $2^j$ exactly dividing $\ell-1$.  For an odd prime $\ell\neq p$ with $2^j$ exactly dividing $\ell-1$, the order of $p$ modulo $\ell$ is odd exactly when $p^{(\ell-1)/2^j}\equiv1\pmod\ell$, that is, when $p$ is a $2^j$-th power modulo $\ell$.  Hence, up to finitely many ramified primes, $P_j$ is the set of primes that split completely in $K_j=\Q(\zeta_{2^j},p^{1/2^j})$ but not in $K_j'=K_j(\zeta_{2^{j+1}})$; a prime that splits completely in $K_j$ does so in $K_j'$ exactly when $\ell\equiv1\pmod{2^{j+1}}$.  So by the Chebotarev density theorem it has natural density $d_j=[K_j:\Q]^{-1}-[K_j':\Q]^{-1}$.  The union of the $P_j$ with $j>J$ is contained in the set of primes $\ell\equiv1\pmod{2^{J+1}}$, which has density $2^{-J}$.  Letting $J\to\infty$ shows that $P$ has natural density $\sum_jd_j$.  For $p$ odd and $r\in\{j,j+1\}$, the field $\Q(\zeta_{2^r})$ has degree $2^{r-1}$ and is unramified at $p$, so $X^{2^j}-p$ remains Eisenstein at every prime above $p$ in $\Q(\zeta_{2^r})$.  Hence $[\Q(\zeta_{2^r},p^{1/2^j}):\Q]=2^{j+r-1}$, giving $[K_j:\Q]=2^{2j-1}$ and $[K_j':\Q]=4^j$; thus $d_j=4^{-j}$ and the sum is $\tfrac13$.  For $p=2$, one has $\Q(\zeta_8)=\Q(i,\sqrt2)$.  For $j=1$, $K_1=\Q(\sqrt2)$ and $K_1'=\Q(\zeta_8)$ have degrees $2$ and $4$.  For $j=2$, $X^4-2$ is Eisenstein at $2$ and $i\notin\Q(2^{1/4})\subset\mathbb R$, so $K_2=\Q(i,2^{1/4})$ has degree $8$, while $\Q(\zeta_8)\subseteq K_2$ gives $K_2'=K_2$.  For $j\geq3$ and $r\in\{j,j+1\}$, put $F=\Q(\zeta_{2^r})$, which has degree $2^{r-1}$ and contains $\sqrt2$ and $\zeta_{2^{j-1}}$.  If $\sqrt2$ had order less than $2^{j-1}$ in $F^\times/(F^\times)^{2^{j-1}}$, then $(\sqrt2)^{2^{j-2}}=b^{2^{j-1}}$ for some $b\in F^\times$, so $\sqrt2/b^2$ would be a $2^{j-2}$-th root of unity.  Since $\zeta_{2^{j-1}}\in F$, every $2^{j-2}$-th root of unity is a square in $F$, so $\sqrt2\in(F^\times)^2$ and hence $2^{1/4}\in F$; this is impossible because $F/\Q$ is abelian whereas $\Q(2^{1/4})/\Q$ is not Galois.  By Kummer theory, $[F(2^{1/2^j}):F]=2^{j-1}$, so $[K_j:\Q]=4^{j-1}$ and $[K_j':\Q]=2^{2j-1}$.  The sum is therefore $\tfrac14+0+\sum_{j\geq3}2^{1-2j}=\tfrac7{24}$.  These densities are due to Hasse \cite{Hasse}; natural density was established by Odoni \cite{Odoni} and Wiertelak \cite{Wiertelak}.

(2) By the quantitative form of (1) due to Wiertelak \cite[Theorem~2]{Wiertelak}, $\#\{\ell\in P:\ell\leq z\}=\delta_p\pi(z)+O_p(z(\log\log z)^4/(\log z)^3)$.  Partial summation gives $\sum_{\ell\in P,\ \ell\leq z}1/\ell=\delta_p\log\log z+b_p+o(1)$ for a constant $b_p$, and the claim follows on taking logarithms.
\end{proof}

We use Wirsing's theorem \cite[Satz~1]{Wirsing}: if $h\geq0$ is multiplicative, there exist constants $c_1,c_2$ with $c_2<2$ such that $h(\ell^a)\leq c_1c_2^a$ for all primes $\ell$ and $a\geq2$, and $\sum_{\ell\leq x}h(\ell)\sim\tau x/\log x$ as $x\to\infty$ with $\tau>0$, then as $z\to\infty$,
\begin{equation}\label{eq:wirsing}
  \sum_{m\leq z}h(m)\sim\frac{e^{-\gamma\tau}}{\Gamma(\tau)}\,\frac{z}{\log z}\prod_{\ell\leq z}\sum_{a\geq0}\frac{h(\ell^a)}{\ell^a},
\end{equation}
where $\gamma$ is Euler's constant.

Write $\mathbf g(m)=m/\ph(m)$, and for a prime $\ell$ let $\Lambda(\ell)=\sum_{a\geq0}f(\ell^a)\ell^{-a}$ and $\pi_\ell=(\Lambda(\ell)-1)/\Lambda(\ell)$.  Note that $\pi_\ell\leq1/\ell$, and $\mathbf g(\ell^a)=\ell/(\ell-1)\leq2$ for $a\geq1$.  For $k\geq0$ put
\begin{equation}
  M_k(z)=\sum_{m\leq z}f(m)\,\mathbf g(m)^k,\qquad
  \mu_k=\prod_\ell\Bigl(1+\pi_\ell\bigl(\mathbf g(\ell)^k-1\bigr)\Bigr).
\end{equation}
The product converges absolutely, since its factors are $1+O_k(\ell^{-2})$.

\begin{lemma}\label{lem:moments}
\begin{enumerate}
\item $M_0(z)\sim\dfrac{e^{-\gamma\delta_p}}{\Gamma(\delta_p)}\,\dfrac{z}{\log z}\displaystyle\prod_{\ell\leq z}\Lambda(\ell)$, and $M_0(tz)\sim tM_0(z)$ for every fixed $t>0$.
\item $M_k(z)\sim\mu_kM_0(z)$ for every $k\geq0$.
\item $M_0(cz)\ll_pcM_0(z)$ and $M_3(z)\ll_pM_0(z)$, uniformly for $c\geq1$ and $z\geq1$.
\end{enumerate}
\end{lemma}

\begin{proof}
The function $f\mathbf g^k$ is nonnegative and multiplicative, with $f(\ell^a)\mathbf g(\ell^a)^k\leq2^k$.  Since $\mathbf g(\ell)^k=1+O_k(1/\ell)$, Lemma~\ref{lem:P}(1) gives $\sum_{\ell\leq x}f(\ell)\mathbf g(\ell)^k=(\delta_p+o(1))\,x/\log x$.  Hence \eqref{eq:wirsing} applies with $\tau=\delta_p$, and the local factor at $\ell$ is $1+\mathbf g(\ell)^k(\Lambda(\ell)-1)$.  For $k=0$ this is the first part of (1).  Dividing the asymptotic for $k$ by that for $k=0$ gives the product over $\ell\leq z$ of $1+\pi_\ell(\mathbf g(\ell)^k-1)$, which tends to $\mu_k$; this is (2).  For the second part of (1), it suffices to take $t\geq1$, since replacing $z$ by $tz$ and $t$ by $t^{-1}$ yields the case $0<t<1$.  Then $\log(tz)\sim\log z$, and since $1\leq\Lambda(\ell)\leq(1-1/\ell)^{-1}$ and $\sum_{z<\ell\leq tz}1/\ell\to0$ as $z\to\infty$, we have $\prod_{z<\ell\leq tz}\Lambda(\ell)\to1$, whence $M_0(tz)\sim tM_0(z)$.  For (3), part (1) gives $M_0(z)\asymp_p(z/\log z)\prod_{\ell\leq z}\Lambda(\ell)$ for $z\geq2$, and $\prod_{z<\ell\leq cz}\Lambda(\ell)\leq\prod_{z<\ell\leq cz}(1-1/\ell)^{-1}\ll\log(cz)/\log z$ by Mertens' theorem; for $1\leq z<2$ one has $M_0(z)=1$ and $M_0(cz)\leq2c$.  For the bound on $M_3$, part (2) provides $z_0$ such that $M_3(z)\leq2\mu_3M_0(z)$ for $z\geq z_0$, while $M_3(z)\leq z_0^3M_0(z)$ for $z<z_0$, since $\mathbf g(m)\leq m$.  The third moment is used only for convenience: any fixed moment of order greater than $1$ would serve in the proof of Theorem~\ref{thm:second}.
\end{proof}

\begin{lemma}[Limit law of $m/\ph(m)$]\label{lem:law}
There is a distribution function $D$, supported on $[1,\infty)$ and with moments $\int t^k\,dD(t)=\mu_k$ for all $k\geq0$, such that for all continuity points $s<t$ of $D$,
\begin{equation}
  \#\{m\leq z:f(m)=1,\ s<\mathbf g(m)\leq t\}=\bigl(D(t)-D(s)+o(1)\bigr)M_0(z)\qquad(z\to\infty).
\end{equation}
\end{lemma}

\begin{proof}
Let $(X_\ell)$ be independent random variables with $X_\ell=\mathbf g(\ell)$ with probability $\pi_\ell$ and $X_\ell=1$ otherwise.  Since $\sum_\ell\pi_\ell\log\mathbf g(\ell)<\infty$, the product $X=\prod_\ell X_\ell$ converges almost surely, and by monotone convergence $E[X^k]=\mu_k$.  Let $D$ be the distribution function of $X$.

We bound $\mu_k$.  For $\ell\leq k$ the factor of $\mu_k$ at $\ell$ is at most $\mathbf g(\ell)^k$.  For $\ell>k$ we have $\mathbf g(\ell)^k-1\leq e^{k/(\ell-1)}-1\leq2k/(\ell-1)$, so the factor is at most $1+2k/(\ell(\ell-1))$, and the product of these factors over $\ell>k$ is at most $e^2$.  By Mertens' theorem, $\mu_k\leq(B\log(k+2))^k$ for an absolute constant $B$.  Hence $\sum_k\mu_k\theta^k/k!$ converges for every $\theta$, and the law of $X$ is determined by its moments \cite[Theorem~30.1]{Billingsley}.

By Lemma~\ref{lem:moments}(2), the $k$-th moment of $\mathbf g$ with respect to the uniform probability measure on $\{m\leq z:f(m)=1\}$ tends to $\mu_k$ for every $k$.  By the method of moments \cite[Theorem~30.2]{Billingsley}, these measures converge weakly to the law of $X$, which is the statement.
\end{proof}

\begin{theorem}[Second-order term over square fields]\label{thm:second}
As $y\to\infty$,
\begin{equation}\label{eq:second}
  \mathcal O_p(y)\sim C_p\,\frac{y}{(\log y)^{1-\delta_p}},
  \qquad
  C_p=\frac{e^{-\gamma\delta_p}}{\Gamma(\delta_p)}\;\lambda_p(2)\;\mathfrak M_p\prod_{\ell\in P}\Bigl(1+\frac1{\ell(\ell-1)}\Bigr).
\end{equation}
Consequently, for $q=p^n$ with $n$ even,
\begin{equation}\label{eq:second-mean}
  \frac1x\sum_{g\leq x}G_{q,g}=2\A-\frac{C_p+o(1)}{(\log x)^{1-\delta_p}} .
\end{equation}
\end{theorem}

Here $\delta_p=\tfrac13$ for $p$ odd and $\delta_2=\tfrac7{24}$, the constant $\mathfrak M_p$ is the Mertens-type constant of Lemma~\ref{lem:P}, and the last product is the part of $\A=\prod_\ell(1+1/(\ell(\ell-1)))$ supported on $P$.  Equivalently, $C_p=\Gamma(\delta_p)^{-1}\prod_\ell(1-1/\ell)^{\delta_p}\lambda_p(\ell)$ with $\lambda_p(\ell)=\sum_{a\geq0}f(\ell^a)/\ph(\ell^a)$, the product being taken over primes in increasing order.

\begin{proof}
We have $\mathcal O_p(y)=\#\{m:f(m)=1,\ m\leq y\,\mathbf g(m)\}$.  We first show that
\begin{equation}\label{eq:transfer}
  \mathcal O_p(y)\sim\mu_1M_0(y).
\end{equation}
The function $D$ vanishes on $[0,1)$.  Fix a continuity point $T>1$ of $D$ and continuity points $t_1<\dots<t_r=T$ of $D$ with $t_1>1$, and put $t_0=1$.  Let $I_1=[t_0,t_1]$ and $I_i=(t_{i-1},t_i]$ for $i\geq2$.  If $\mathbf g(m)\in I_i$ and $m\leq yt_{i-1}$, then $m\leq y\,\mathbf g(m)$; and if $\mathbf g(m)\in I_i$ and $m\leq y\,\mathbf g(m)$, then $m\leq yt_i$.  Hence
\begin{multline}
  \sum_{i=1}^r\#\{m\leq yt_{i-1}:f(m)=1,\ \mathbf g(m)\in I_i\}\leq \mathcal O_p(y)\\
  \leq\sum_{i=1}^r\#\{m\leq yt_i:f(m)=1,\ \mathbf g(m)\in I_i\}+R_T(y),
\end{multline}
where $R_T(y)$ counts the $m$ with $f(m)=1$, $\mathbf g(m)>T$, and $m\leq y\,\mathbf g(m)$.  By Lemma~\ref{lem:law} (applied with $s=\tfrac12$ for $I_1$) and Lemma~\ref{lem:moments}(1), the $i$-th terms on the two sides are $(t_{i-1}D(I_i)+o(1))M_0(y)$ and $(t_iD(I_i)+o(1))M_0(y)$, where $D(I_1)=D(t_1)$ and $D(I_i)=D(t_i)-D(t_{i-1})$ for $i\geq2$.

To bound $R_T(y)$, let $m$ be counted by it and choose $k\geq0$ with $2^kT<\mathbf g(m)\leq2^{k+1}T$.  Then $m\leq2^{k+1}Ty$, so by Lemma~\ref{lem:moments}(3),
\begin{equation}
  R_T(y)\leq\sum_{k\geq0}\frac{M_3(2^{k+1}Ty)}{(2^kT)^3}\ll_p\sum_{k\geq0}\frac{2^{k+1}T\,M_0(y)}{(2^kT)^3}=\tfrac83\,\frac{M_0(y)}{T^2}.
\end{equation}
Dividing by $M_0(y)$, letting $y\to\infty$, and then refining the partition, we find that the lower and upper limits of $\mathcal O_p(y)/M_0(y)$ lie between $\int_{[1,T]}t\,dD(t)$ and $\int_{[1,T]}t\,dD(t)+O_p(T^{-2})$.  Letting $T\to\infty$ through continuity points of $D$ gives \eqref{eq:transfer}, since $\int t\,dD(t)=\mu_1$.

Next, $1+\pi_\ell(\mathbf g(\ell)-1)=\lambda_p(\ell)/\Lambda(\ell)$, because $\mathbf g(\ell)\ell^{-a}=1/\ph(\ell^a)$ for $a\geq1$.  So $\mu_1=\prod_\ell\lambda_p(\ell)/\Lambda(\ell)$, and \eqref{eq:transfer} with Lemma~\ref{lem:moments}(1) gives
\begin{equation}\label{eq:second-trunc}
  \mathcal O_p(y)\sim\frac{e^{-\gamma\delta_p}}{\Gamma(\delta_p)}\,\frac{y}{\log y}\prod_{\ell\leq y}\lambda_p(\ell).
\end{equation}
Now $\lambda_p(\ell)=1$ unless $\ell=2$ or $\ell\in P$, and for $\ell\in P$,
\begin{equation}
  \lambda_p(\ell)=1+\frac{\ell}{(\ell-1)^2}=\Bigl(1-\frac1\ell\Bigr)^{-1}\Bigl(1+\frac1{\ell(\ell-1)}\Bigr).
\end{equation}
By Lemma~\ref{lem:P}(2), $\prod_{\ell\leq y}\lambda_p(\ell)\sim\lambda_p(2)\,\mathfrak M_p\,(\log y)^{\delta_p}\prod_{\ell\in P}(1+1/(\ell(\ell-1)))$, which gives \eqref{eq:second}.  The alternative expression for $C_p$ follows from $\prod_{\ell\leq y}(1-1/\ell)\sim e^{-\gamma}/\log y$.

Finally, by the identity in the proof of Theorem~\ref{thm:D},
\begin{equation}
  \sum_{g\leq x}G_{q,g}=\Phi(2x)-\mathcal O_p(2x)+\mathcal O_p(x)+O(1),
\end{equation}
and $\mathcal O_p(2x)-\mathcal O_p(x)=(C_p+o(1))\,x/(\log x)^{1-\delta_p}$ by \eqref{eq:second}.  Bateman's error term for $\Phi(2x)$ is of smaller order, and \eqref{eq:second-mean} follows.
\end{proof}

\begin{remark}
The asymptotic \eqref{eq:second-trunc} uses only the natural density in Lemma~\ref{lem:P}(1), which rests on the Chebotarev density theorem.  The quantitative input of Lemma~\ref{lem:P}(2) is needed only to replace the truncated product by a power of $\log y$.  Proposition~\ref{prop:Mp} below expresses $\mathfrak M_p$, and hence $C_p$, as a convergent product of normalized Dedekind zeta residues, though we know no finite expression in terms of classical constants; numerically $C_2\approx0.4870$, $C_3\approx0.5022$, $C_5\approx0.5969$, $C_7\approx0.7887$, and $C_{13}\approx0.9198$.  These values are those of the truncated product $\Gamma(\delta_p)^{-1}\prod_{\ell\leq z}(1-1/\ell)^{\delta_p}\lambda_p(\ell)$ at $z=1.6\cdot10^7$, with membership in $P$ decided for each prime by one modular exponentiation.  The values at $z=10^5$, $10^6$, and $1.6\cdot10^7$ differ by at most $2\cdot10^{-4}$.  They are numerical approximations and are not certified.  Table~\ref{tab:second} compares \eqref{eq:second} with exact counts.  The difference is between $1.9\%$ and $3.3\%$ at $y=2\cdot10^6$, depending on $p$, and beyond $y=10^5$ it decreases slowly, consistent with a relative error of order $1/\log y$.
\end{remark}

We now express $\mathfrak M_p$ and $C_p$ through the Dedekind zeta residues of the fields occurring in the proof of Lemma~\ref{lem:P}.  For $j\geq1$ set $K_j=\Q(\zeta_{2^j},p^{1/2^j})$, $K_j'=\Q(\zeta_{2^{j+1}},p^{1/2^j})$, $n_j=[K_j:\Q]$, $n_j'=[K_j':\Q]$, and $P_j=\{\ell\in P:2^j\parallel(\ell-1)\}$.  Let $J_p=\{j\geq1:K_j'\neq K_j\}$, which consists of all $j\geq1$ for $p$ odd and all $j\neq2$ for $p=2$.  For $j\in J_p$ one has $n_j'=2n_j$ and $d_j=1/n_j-1/n_j'=1/n_j'$, with $n_j'=4^j$ for $p$ odd, $n_1'=4$, and $n_j'=2^{2j-1}$ for $p=2$ and $j\geq3$ (as in the proof of Lemma~\ref{lem:P}); for $p=2$ and $j=2$ the set $P_2$ is empty, since $4\parallel(\ell-1)$ implies $\ell\equiv5\pmod8$, whence $\operatorname{ord}_\ell(2)$ is even.

For a finite Galois extension $K/\Q$ of degree $n$, let $\kappa_K$ denote the residue of $\zeta_K(s)$ at $s=1$, and define
\begin{equation}\label{eq:GK}
  G_K(s)=\prod_{\substack{\ell\text{ unramified in }K\\ f_\ell\geq2}}\bigl(1-\ell^{-f_\ell s}\bigr)^{1/f_\ell}
  \prod_{\ell\text{ ramified in }K}\prod_{\mathfrak P\mid\ell}\bigl(1-N\mathfrak P^{-s}\bigr)^{1/n},
\end{equation}
where $f_\ell$ is the residue degree of $\ell$ in $K$.  Only finitely many primes ramify in $K$, and each ramified factor $(1-N\mathfrak P^{-s})^{1/n}$ (with the principal branch) is holomorphic and nonzero for $\operatorname{Re}s>0$.  For unramified $\ell$ with $f_\ell\geq2$ one has $|\ell^{-f_\ell s}|\leq\ell^{-2\operatorname{Re}s}$, so the product \eqref{eq:GK} converges absolutely and uniformly on compact subsets of $\operatorname{Re}s>\tfrac12$; hence $G_K(s)$ is holomorphic and nonzero for $\operatorname{Re}s>\tfrac12$, and positive for real $s>\tfrac12$.  For $s>1$, an unramified prime $\ell$ contributes $(1-\ell^{-f_\ell s})^{-n/f_\ell}$ to $\zeta_K(s)$ and splits completely in $K$ exactly when $f_\ell=1$, so the Euler product of $\zeta_K(s)$ gives
\begin{equation}\label{eq:split-euler}
  \prod_{\ell\text{ splits completely in }K}(1-\ell^{-s})^{-1}=\zeta_K(s)^{1/n}G_K(s).
\end{equation}
For $j\in J_p$ put
\begin{equation}\label{eq:Aj}
  A_j=\kappa_{K_j}^{1/n_j}\kappa_{K_j'}^{-1/n_j'}\,\frac{G_{K_j}(1)}{G_{K_j'}(1)},
\end{equation}
and set $\varepsilon_p=\tfrac12$ if $p\equiv1\pmod8$ and $\varepsilon_p=1$ otherwise.

\begin{proposition}[Residue formula for $\mathfrak M_p$]\label{prop:Mp}
The product $\prod_{j\in J_p}A_j$ converges, and
\begin{equation}\label{eq:Mp-prod}
  \mathfrak M_p=\varepsilon_p\,e^{\gamma\delta_p}\prod_{j\in J_p}A_j,
  \qquad
  C_p=\varepsilon_p\,\Gamma(\delta_p)^{-1}\lambda_p(2)\prod_{\ell\in P}\Bigl(1+\frac1{\ell(\ell-1)}\Bigr)\prod_{j\in J_p}A_j.
\end{equation}
Moreover, for each $j\in J_p$,
\begin{equation}\label{eq:Pj-limit}
  \lim_{z\to\infty}(\log z)^{-d_j}\prod_{\ell\in P_j,\ \ell\leq z}\Bigl(1-\frac1\ell\Bigr)^{-1}
  =\begin{cases}
  \varepsilon_p\,e^{\gamma d_1}A_1,&j=1,\\
  e^{\gamma d_j}A_j,&j>1.
  \end{cases}
\end{equation}
For every $j\in J_p$ one has
\begin{equation}\label{eq:Aj-Hecke}
  A_j=\Bigl(\frac{\kappa_{K_j}}{L(1,\chi_j)}\Bigr)^{1/n_j'}\frac{G_{K_j}(1)}{G_{K_j'}(1)},
\end{equation}
where $\chi_j$ is the quadratic Hecke character attached to $K_j'/K_j$.  For $j=1$ and $p$ odd, $K_1=\Q(\sqrt p)$, $K_1'=\Q(i,\sqrt p)$, and
\begin{equation}\label{eq:A1-odd}
  A_1=\Bigl(\frac{L(1,\chi_{(p)})}{L(1,\chi_{-4})L(1,\chi_{(-p)})}\Bigr)^{1/4}\frac{G_{K_1}(1)}{G_{K_1'}(1)},
\end{equation}
where $\chi_{(d)}$ is the primitive quadratic Dirichlet character of $\Q(\sqrt d)$ \textup{(}so $\chi_{(-1)}=\chi_{-4}$\textup{)}; for $p=2$, $K_1=\Q(\sqrt2)$, $K_1'=\Q(\zeta_8)$, and \eqref{eq:A1-odd} holds with $\chi_8$, $\chi_{-4}$, $\chi_{-8}$ in place of $\chi_{(p)}$, $\chi_{-4}$, $\chi_{(-p)}$.
\end{proposition}

\begin{proof}
We proceed in four steps, writing $S_Q(z)=\sum_{\ell\in Q,\ \ell\leq z}1/\ell$ for a set of primes $Q$.

\emph{Step~0: $P_j$ as a Frobenius class.}
Let $j\in J_p$.  Since $K_j$ is the splitting field of $X^{2^j}-p$ over $\Q$ and $K_j'=K_j(\zeta_{2^{j+1}})$, both $K_j/\Q$ and $K_j'/\Q$ are Galois, and only primes dividing $2p$ can ramify in $K_j'$.  In fact both $2$ and $p$ ramify in $K_j'$: the polynomial $X^{2^j}-p$ is Eisenstein at $p$, so $p$ is totally ramified in $\Q(p^{1/2^j})\subseteq K_j\subseteq K_j'$; and $i=\zeta_4\in\Q(\zeta_{2^{j+1}})\subseteq K_j'$, so $2$ ramifies in $K_j'$.  Thus the primes unramified in $K_j'$ are precisely the primes $\ell\nmid 2p$.

Because $K_j'\neq K_j$ and $\zeta_{2^{j+1}}^2=\zeta_{2^j}\in K_j$, the subgroup $H_j=\operatorname{Gal}(K_j'/K_j)$ is normal of order $2$ in $G_j'=\operatorname{Gal}(K_j'/\Q)$, hence central in $G_j'$.  Let $\sigma_j$ be the generator of $H_j$; then $\{\sigma_j\}$ is a conjugacy class of size $1$ in $G_j'$.  For a prime $\ell\nmid 2p$, one has $\operatorname{Frob}_\ell=\sigma_j$ in $G_j'$ if and only if $\ell$ splits completely in $K_j$ and not in $K_j'$.  Since $\ell\nmid 2p$, $\ell$ does not divide the discriminant of $X^{2^j}-p$, so $\ell$ splits completely in $K_j=\Q(\zeta_{2^j},p^{1/2^j})$ and not in $K_j'=K_j(\zeta_{2^{j+1}})$ if and only if $2^j\parallel(\ell-1)$ and $X^{2^j}-p$ splits into linear factors modulo $\ell$, which is equivalent to $p^{(\ell-1)/2^j}\equiv1\pmod\ell$.  Writing $\ell-1=2^ju$ with $u$ odd, the congruence $p^u\equiv1\pmod\ell$ holds exactly when $\operatorname{ord}_\ell(p)$ is odd.  Hence
\begin{equation}\label{eq:Pj-frob}
  P_j=\{\ell\text{ unramified in }K_j':\operatorname{Frob}_\ell=\sigma_j\},
\end{equation}
which has natural density $|\{\sigma_j\}|/|G_j'|=1/n_j'=d_j$.

We also compare $P_j$ with the set of all primes that split completely in $K_j$ and not in $K_j'$.  They agree on all $\ell\nmid 2p$, and the prime $p$ ramifies in $K_j$, so $p$ splits completely in neither field.  For $\ell=2$ and $p$ odd, if $j\geq2$ then $i\in K_j$ and $2$ ramifies in $K_j$; if $j=1$ then $K_1=\Q(\sqrt p)$, in which $2$ ramifies for $p\equiv3\pmod4$, is inert for $p\equiv5\pmod8$, and splits completely for $p\equiv1\pmod8$, whereas $2$ ramifies in $K_1'$.  Therefore the set of primes splitting completely in $K_j$ and not in $K_j'$ is $P_1\cup\{2\}$ when $j=1$ and $p\equiv1\pmod8$, and equals $P_j$ in all other cases.

\emph{Step~1: An Abelian lemma.}
Let $Q$ be a set of primes such that $S_Q(z)=d\log\log z+b+o(1)$ as $z\to\infty$.  We show that
\begin{equation}\label{eq:abelian}
  \sum_{\ell\in Q}\ell^{-s}=d\log\frac{1}{s-1}+b-\gamma d+o(1)\qquad(s\to1^+).
\end{equation}
For $s>1$, partial summation gives $\sum_{\ell\in Q}\ell^{-s}=(s-1)\int_2^\infty S_Q(t)\,t^{-s}\,dt$, since $S_Q(t)=0$ for $t<2$ and $S_Q(t)t^{-(s-1)}\to0$ as $t\to\infty$.  Write $S_Q(t)=d\log\log t+b+r(t)$, where $r(t)$ is bounded on $[2,\infty)$ and $r(t)\to0$ as $t\to\infty$.  Substituting $u=(s-1)\log t$ gives
\begin{align*}
  (s-1)\int_2^\infty(\log\log t)\,t^{-s}\,dt
  &=\int_{(s-1)\log2}^\infty\Bigl(\log u+\log\frac{1}{s-1}\Bigr)e^{-u}\,du\\
  &=2^{-(s-1)}\log\frac{1}{s-1}+\int_{(s-1)\log2}^\infty(\log u)e^{-u}\,du.
\end{align*}
As $s\to1^+$, the first term is $\log(1/(s-1))+O((s-1)\log(1/(s-1)))=\log(1/(s-1))+o(1)$, and the integral tends to $\int_0^\infty(\log u)e^{-u}\,du=\Gamma'(1)=-\gamma$.  Next, $(s-1)\int_2^\infty b\,t^{-s}\,dt=b\,2^{-(s-1)}=b+o(1)$.  Finally, given $\eta>0$, choose $T\geq2$ so that $|r(t)|\leq\eta$ for $t\geq T$, and set $M=\sup_{t\geq2}|r(t)|$; then
\begin{equation*}
  \Bigl|(s-1)\int_2^\infty r(t)\,t^{-s}\,dt\Bigr|
  \leq M\bigl(2^{-(s-1)}-T^{-(s-1)}\bigr)+\eta\,T^{-(s-1)}\longrightarrow\eta\qquad(s\to1^+).
\end{equation*}
Since $\eta>0$ is arbitrary, this term is $o(1)$, proving \eqref{eq:abelian}.

\emph{Step~2: A single $j\in J_p$.}
Fix $j\in J_p$.  Define $\varepsilon_{p,j}(s)=1-2^{-s}$ if $j=1$ and $p\equiv1\pmod8$, and $\varepsilon_{p,j}(s)=1$ otherwise, so $\varepsilon_{p,1}(1)=\varepsilon_p$ and $\varepsilon_{p,j}(1)=1$ for $j>1$.  By \eqref{eq:split-euler} for $K_j$ and $K_j'$ and the comparison in Step~0, for $s>1$ we have
\begin{equation*}
  \prod_{\ell\in P_j}(1-\ell^{-s})^{-1}
  =\varepsilon_{p,j}(s)\,\frac{\zeta_{K_j}(s)^{1/n_j}G_{K_j}(s)}{\zeta_{K_j'}(s)^{1/n_j'}G_{K_j'}(s)}.
\end{equation*}
Since $\zeta_K(s)\sim\kappa_K(s-1)^{-1}$ as $s\to1^+$, $G_K$ is continuous and positive at $s=1$, and $d_j=1/n_j-1/n_j'$, multiplying by $(s-1)^{d_j}$ and letting $s\to1^+$ yields
\begin{equation*}
  \lim_{s\to1^+}(s-1)^{d_j}\prod_{\ell\in P_j}(1-\ell^{-s})^{-1}=\varepsilon_{p,j}(1)A_j.
\end{equation*}
Taking logarithms and expanding $-\log(1-\ell^{-s})=\ell^{-s}+\sum_{k\geq2}\ell^{-ks}/k$ gives
\begin{equation}\label{eq:step2-dirichlet}
  \sum_{\ell\in P_j}\ell^{-s}+\sum_{\ell\in P_j}\sum_{k\geq2}\frac{1}{k\ell^{ks}}
  =d_j\log\frac{1}{s-1}+\log\bigl(\varepsilon_{p,j}(1)A_j\bigr)+o(1)\qquad(s\to1^+).
\end{equation}
The double sum is dominated termwise by $1/(k\ell^k)$, whose sum over all primes $\ell$ and $k\geq2$ is finite, so as $s\to1^+$ it converges to $R_j:=\sum_{\ell\in P_j}\sum_{k\geq2}1/(k\ell^k)$.

Let $\pi_{P_j}(t)=\#\{\ell\in P_j:\ell\leq t\}$, $\operatorname{Li}(t)=\int_2^tdu/\log u$, and $E_j(t)=\pi_{P_j}(t)-d_j\operatorname{Li}(t)$.  By \eqref{eq:Pj-frob} and the effective Chebotarev density theorem \cite{LagariasOdlyzko} for the fixed field $K_j'$, we have $E_j(t)\ll_{K_j'}t(\log t)^{-2}$ for $t\geq2$.  Since $2\notin P_j$, we have $E_j(2)=0$, and Stieltjes integration by parts gives, for $z\geq2$,
\begin{align}
  S_{P_j}(z)
  =\int_2^z\frac{d\pi_{P_j}(t)}{t}
  &=d_j\int_2^z\frac{dt}{t\log t}+\frac{E_j(z)}{z}+\int_2^z\frac{E_j(t)}{t^2}\,dt\nonumber\\
  &=d_j\log\log z+b_j+\frac{E_j(z)}{z}-\int_z^\infty\frac{E_j(t)}{t^2}\,dt,\label{eq:SPj-ibp}
\end{align}
where $b_j=-d_j\log\log2+\int_2^\infty E_j(t)t^{-2}\,dt$ converges.  Thus $S_{P_j}(z)=d_j\log\log z+b_j+o(1)$ as $z\to\infty$.  Applying \eqref{eq:abelian} to $Q=P_j$ and comparing with \eqref{eq:step2-dirichlet} yields
\begin{equation}\label{eq:bj-Aj}
  b_j+R_j=\log\bigl(\varepsilon_{p,j}(1)e^{\gamma d_j}A_j\bigr).
\end{equation}
Hence
\begin{equation*}
  \log\Bigl((\log z)^{-d_j}\prod_{\ell\in P_j,\ \ell\leq z}\Bigl(1-\frac1\ell\Bigr)^{-1}\Bigr)
  =S_{P_j}(z)-d_j\log\log z+\sum_{\ell\in P_j,\ \ell\leq z}\sum_{k\geq2}\frac{1}{k\ell^k}
  \longrightarrow b_j+R_j
\end{equation*}
as $z\to\infty$, and exponentiating gives \eqref{eq:Pj-limit}.

\emph{Step~3: Uniformity across $j$.}
For $z$ sufficiently large, put $J(z)=\lfloor 2\log(\log\log z)/\log2\rfloor\geq2$ and $\vartheta_J=\sum_{j\in J_p,\ j>J}d_j$.  From the values of $d_j$ in the proof of Lemma~\ref{lem:P}, we have $\vartheta_J=\tfrac13\cdot 4^{-J}$ for $p$ odd and $\vartheta_J=\tfrac23\cdot 4^{-J}$ for $p=2$ and $J\geq2$.  Since $P=\bigsqcup_{j\in J_p}P_j$ and $\delta_p=\sum_{j\in J_p}d_j$,
\begin{equation}\label{eq:SP-split}
  S_P(z)-\delta_p\log\log z-\sum_{\substack{j\in J_p\\ j\leq J(z)}}b_j
  =\sum_{\substack{j\in J_p\\ j\leq J(z)}}\bigl(S_{P_j}(z)-d_j\log\log z-b_j\bigr)
  +\sum_{\substack{j\in J_p\\ j>J(z)}}S_{P_j}(z)
  -\vartheta_{J(z)}\log\log z.
\end{equation}

(a) \emph{The tail $j>J(z)$.}  Set $N=2^{J(z)+1}$, so $(\log\log z)^2<N\leq 2(\log\log z)^2$ and $\ph(N)=2^{J(z)}$.  Every prime in $\bigcup_{j>J(z)}P_j$ satisfies $\ell\equiv1\pmod N$, so $\sum_{j>J(z)}S_{P_j}(z)\leq\sum_{\ell\leq z,\ \ell\equiv1\pmod N}1/\ell$.  For $z$ large enough we have $N^2<z$.  The primes $\ell\leq N^2$ with $\ell\equiv1\pmod N$ have the form $kN+1$ with $1\leq k<N$, contributing at most
\begin{equation*}
  \sum_{1\leq k<N}\frac{1}{kN+1}<\frac1N\sum_{1\leq k<N}\frac1k\ll\frac{\log N}{N}\ll 2^{-J(z)}\log\log\log z.
\end{equation*}
For $N^2<\ell\leq z$, partial summation gives
\begin{equation*}
  \sum_{\substack{N^2<\ell\leq z\\ \ell\equiv1\pmod N}}\frac1\ell
  \leq\frac{\pi(z;N,1)}{z}+\int_{N^2}^z\frac{\pi(t;N,1)}{t^2}\,dt,
\end{equation*}
where $\pi(x;N,1)$ counts primes $\ell\leq x$ with $\ell\equiv1\pmod N$.  By the Brun--Titchmarsh inequality \cite{MontgomeryVaughan}, $\pi(t;N,1)\leq 2t/(\ph(N)\log(t/N))$ for $t>N$.  For $t\geq N^2$ we have $\log(t/N)\geq\tfrac12\log t$, whence $\pi(t;N,1)\leq 4t/(\ph(N)\log t)$ and
\begin{equation*}
  \sum_{\substack{N^2<\ell\leq z\\ \ell\equiv1\pmod N}}\frac1\ell
  \leq\frac{4}{\ph(N)\log z}+\frac{4}{\ph(N)}\int_{N^2}^z\frac{dt}{t\log t}
  \ll 2^{-J(z)}\log\log z.
\end{equation*}
Combining both ranges gives $\sum_{j>J(z)}S_{P_j}(z)\ll 2^{-J(z)}\log\log z\ll(\log\log z)^{-1}\to0$ as $z\to\infty$.  Also $\vartheta_{J(z)}\log\log z\ll 4^{-J(z)}\log\log z\ll(\log\log z)^{-3}\to0$.

(b) \emph{The range $j\leq J(z)$.}  For a finite Galois extension $L/\Q$ of degree $n_L=[L:\Q]>1$ with Galois group $G$, absolute discriminant $\Delta_L=|\operatorname{disc}(L/\Q)|$, and a conjugacy class $C\subseteq G$, the effective Chebotarev density theorem \cite{LagariasOdlyzko} provides absolute constants $c,c'>0$ such that whenever $\log t\geq 10n_L(\log\Delta_L)^2$,
\begin{equation}\label{eq:LO}
  \Bigl|\pi_C(t)-\frac{|C|}{|G|}\operatorname{Li}(t)\Bigr|
  \leq\frac{|C|}{|G|}\operatorname{Li}(t^{\beta_0})
  +c\,t\exp\bigl(-c'n_L^{-1/2}(\log t)^{1/2}\bigr),
\end{equation}
where $\pi_C(t)$ counts unramified primes $\ell\leq t$ with $\operatorname{Frob}_\ell\in C$, and the term $\operatorname{Li}(t^{\beta_0})$ is present only if $\zeta_L$ has a real zero $\beta_0$ with $1-(4\log\Delta_L)^{-1}\leq\beta_0<1$.  Such a zero is real and simple \cite{LagariasOdlyzko}, and by a theorem of Stark \cite[Theorem~3]{Stark}, for $L/\Q$ normal a real simple zero of $\zeta_L$ is a zero of $\zeta_k$ for a subfield $k\subseteq L$ with $[k:\Q]\leq2$.

We apply \eqref{eq:LO} to $L=K_j'$ and $C=\{\sigma_j\}$ for $j\in J_p$ with $j\leq J(z)$.  Every quadratic subfield $k\subseteq K_j'$ is unramified outside $\{2,p\}$, since $K_j'$ is; writing $k=\Q(\sqrt d)$ with $d\neq1$ squarefree, every odd prime dividing $d$ ramifies in $k$, so $d$ represents a nontrivial class in the subgroup $\langle-1,2,p\rangle$ of $\Q^\times/(\Q^\times)^2$.  Since each of the finitely many functions $\zeta_k$ (for $k=\Q$ or such a quadratic field) has a pole at $s=1$ and therefore no real zero sufficiently close to $1$, there exists $\beta^*\in[\tfrac12,1)$, depending only on $p$, such that every possible exceptional zero $\beta_0$ of $\zeta_{K_j'}$ satisfies $\beta_0\leq\beta^*$.

To bound $\Delta_{K_j'}$, note that since $K_j'/\Q$ is Galois and ramified only at primes $\ell\mid 2p$, we have $\Delta_{K_j'}=N_{K_j'/\Q}(\mathfrak D_{K_j'/\Q})=\prod_{\ell\mid 2p}\ell^{(n_j'/e_\ell)w_\ell}$, where $e_\ell$ is the ramification index of $\ell$ in $K_j'$ and $w_\ell=v_{\mathfrak P}(\mathfrak D_{K_j'/\Q})$ is the exponent of any prime $\mathfrak P\mid\ell$ in the different $\mathfrak D_{K_j'/\Q}$.  By the local bound $w_\ell\leq e_\ell-1+e_\ell v_\ell(e_\ell)$ \cite[Ch.~III, \S6]{SerreLocal}, we have $w_\ell/e_\ell<1+v_\ell(e_\ell)$.  For distinct primes $\ell\mid 2p$, the prime powers $\ell^{v_\ell(e_\ell)}$ are pairwise coprime divisors of $n_j'$ (as $e_\ell\mid n_j'$), so their product divides $n_j'$ and $\sum_{\ell\mid 2p}v_\ell(e_\ell)\log\ell\leq\log n_j'$.  Since $\sum_{\ell\mid 2p}\log\ell\leq\log(2p)$, it follows that
\begin{equation}\label{eq:disc-bound}
  \log\Delta_{K_j'}=n_j'\sum_{\ell\mid 2p}\frac{w_\ell}{e_\ell}\log\ell
  \leq n_j'\bigl(\log n_j'+\log(2p)\bigr).
\end{equation}
For $j\in J_p$ with $j\leq J(z)$ we have $n_j'\leq 4^{J(z)}\leq(\log\log z)^4$, whence
\begin{equation*}
  10n_j'(\log\Delta_{K_j'})^2
  \leq 10(n_j')^3\bigl(\log n_j'+\log(2p)\bigr)^2
  \leq 10(\log\log z)^{12}\bigl(4\log\log\log z+\log(2p)\bigr)^2.
\end{equation*}
For $z$ sufficiently large depending on $p$, the right-hand side is at most $\log z$, so $\log t\geq 10n_j'(\log\Delta_{K_j'})^2$ holds for every $j\in J_p$ with $j\leq J(z)$ and every $t\geq z$.

By \eqref{eq:Pj-frob} and \eqref{eq:LO}, using $\operatorname{Li}(u)\leq u/\log2$ for $u\geq2$ and $(n_j')^{-1/2}\geq(\log\log z)^{-2}$, we obtain for all such $j$ and all $t\geq z$,
\begin{equation*}
  |E_j(t)|\leq\frac{d_j}{\log2}\,t^{\beta^*}+c\,t\exp\bigl(-\alpha(z)(\log t)^{1/2}\bigr),
  \qquad \alpha(z)=c'(\log\log z)^{-2}.
\end{equation*}
We substitute this into \eqref{eq:SPj-ibp}.  The first term contributes at most
\begin{equation*}
  \frac{d_j}{\log2}\Bigl(z^{\beta^*-1}+\int_z^\infty t^{\beta^*-2}\,dt\Bigr)
  =\frac{d_j}{\log2}\Bigl(1+\frac{1}{1-\beta^*}\Bigr)z^{\beta^*-1}.
\end{equation*}
For the second term, the substitution $u=\alpha(z)(\log t)^{1/2}$ with $U=\alpha(z)(\log z)^{1/2}$ gives
\begin{equation*}
  \int_z^\infty\frac{\exp\bigl(-\alpha(z)(\log t)^{1/2}\bigr)}{t}\,dt
  =\frac{2}{\alpha(z)^2}\int_U^\infty u e^{-u}\,du
  =\frac{2(U+1)}{\alpha(z)^2}\,e^{-U}.
\end{equation*}
Summing over $j\in J_p$ with $j\leq J(z)$ (using $\sum_{j\in J_p}d_j=\delta_p$ and the fact that there are at most $J(z)\ll\log\log\log z$ terms), we get
\begin{equation*}
  \sum_{\substack{j\in J_p\\ j\leq J(z)}}\bigl|S_{P_j}(z)-d_j\log\log z-b_j\bigr|
  \ll_p z^{\beta^*-1}+J(z)\Bigl(1+\frac{U+1}{\alpha(z)^2}\Bigr)e^{-U}.
\end{equation*}
Since $\beta^*<1$, $U=c'(\log z)^{1/2}(\log\log z)^{-2}$, and $J(z)(1+(U+1)/\alpha(z)^2)\ll(\log z)^{1/2}(\log\log z)^3$, the right-hand side tends to $0$ as $z\to\infty$.

(c) \emph{Convergence of $\sum_{j\in J_p}b_j$.}  Inserting (a) and (b) into \eqref{eq:SP-split} gives
\begin{equation*}
  S_P(z)-\delta_p\log\log z=\sum_{\substack{j\in J_p\\ j\leq J(z)}}b_j+o(1)\qquad(z\to\infty).
\end{equation*}
By the proof of Lemma~\ref{lem:P}(2), the left-hand side converges to $b_p$ as $z\to\infty$.  For every sufficiently large integer $M$, taking $z_M=\exp(\exp(2^{M/2}))$ gives $J(z_M)=M$ and $z_M\to\infty$ as $M\to\infty$; hence $\sum_{j\in J_p,\ j\leq M}b_j\to b_p$, so $\sum_{j\in J_p}b_j$ converges to $b_p$.

(d) \emph{Conclusion.}  From the definition of $\mathfrak M_p$ and the proof of Lemma~\ref{lem:P}(2),
\begin{equation*}
  \log\mathfrak M_p
  =\lim_{z\to\infty}\Bigl(S_P(z)-\delta_p\log\log z+\sum_{\ell\in P,\ \ell\leq z}\sum_{k\geq2}\frac{1}{k\ell^k}\Bigr)
  =b_p+\sum_{\ell\in P}\sum_{k\geq2}\frac{1}{k\ell^k}.
\end{equation*}
Since $P=\bigsqcup_{j\in J_p}P_j$ and the double sum has nonnegative terms with finite sum, it equals $\sum_{j\in J_p}R_j$.  Combining this with $\sum_{j\in J_p}b_j=b_p$ and \eqref{eq:bj-Aj} shows that $\sum_{j\in J_p}\log(\varepsilon_{p,j}(1)e^{\gamma d_j}A_j)$ converges to $\log\mathfrak M_p$.  Since $\sum_{j\in J_p}d_j=\delta_p$ converges and $\varepsilon_{p,j}(1)=1$ for $j>1$ while $\varepsilon_{p,1}(1)=\varepsilon_p$, the series $\sum_{j\in J_p}\log A_j$ converges and
\begin{equation*}
  \log\mathfrak M_p=\log\varepsilon_p+\gamma\delta_p+\sum_{j\in J_p}\log A_j.
\end{equation*}
Exponentiating shows that $\prod_{j\in J_p}A_j$ converges and gives the first formula in \eqref{eq:Mp-prod}; substituting it into \eqref{eq:second} gives the formula for $C_p$.

Finally, for $j\in J_p$ the extension $K_j'/K_j$ is quadratic, so $\zeta_{K_j'}(s)=\zeta_{K_j}(s)L(s,\chi_j)$ for the quadratic Hecke character $\chi_j$ of $K_j'/K_j$.  Comparing residues at $s=1$ gives $\kappa_{K_j'}=\kappa_{K_j}L(1,\chi_j)$, and since $n_j'=2n_j$ we obtain $\kappa_{K_j}^{1/n_j}\kappa_{K_j'}^{-1/n_j'}=(\kappa_{K_j}/L(1,\chi_j))^{1/n_j'}$, which is \eqref{eq:Aj-Hecke}.  For $j=1$ and $p$ odd, $K_1=\Q(\sqrt p)$ and $K_1'=\Q(i,\sqrt p)$ is biquadratic with quadratic subfields $\Q(\sqrt p)$, $\Q(i)$, and $\Q(\sqrt{-p})$.  Hence $\zeta_{K_1}(s)=\zeta(s)L(s,\chi_{(p)})$ and $\zeta_{K_1'}(s)=\zeta(s)L(s,\chi_{(p)})L(s,\chi_{-4})L(s,\chi_{(-p)})$.  Taking residues at $s=1$ gives $\kappa_{K_1}=L(1,\chi_{(p)})$ and $\kappa_{K_1'}=L(1,\chi_{(p)})L(1,\chi_{-4})L(1,\chi_{(-p)})$, yielding \eqref{eq:A1-odd}.  For $p=2$, $K_1=\Q(\sqrt2)$ and $K_1'=\Q(\zeta_8)$ has quadratic subfields $\Q(\sqrt2)$, $\Q(i)$, and $\Q(\sqrt{-2})$, with primitive characters $\chi_8$, $\chi_{-4}$, and $\chi_{-8}$, giving the corresponding expression for $A_1$.
\end{proof}

\begin{remark}
For $p\in\{2,3,5\}$ we have $\varepsilon_p=1$.  Computation of the residues with PARI/GP (without certifying the class groups) gives $e^{\gamma/4}A_1=0.904262$ and $e^{\gamma/32}A_3=0.972095$ for $p=2$; $e^{\gamma/4}A_1=0.835197$ and $e^{\gamma/16}A_2=0.991643$ for $p=3$; and $e^{\gamma/4}A_1=0.855228$ and $e^{\gamma/16}A_2=0.925878$ for $p=5$.  These values agree to within $3\cdot10^{-6}$ with the truncated products $(\log z)^{-d_j}\prod_{\ell\in P_j,\ \ell\leq z}(1-1/\ell)^{-1}$ at $z=10^8$.  For $p=17$, where $\varepsilon_p=\tfrac12$, one finds $\varepsilon_pe^{\gamma/4}A_1=0.786025$, against $0.786028$ for the truncated product over $P_1$ at $z=10^8$.  The truncated products $(\log z)^{-\delta_p}\prod_{\ell\in P,\ \ell\leq z}(1-1/\ell)^{-1}$ at $z=10^8$ are $0.86312$, $0.79995$, and $0.76415$ for $p=2,3,5$.  Thus the $j=1$ factor, which by \eqref{eq:A1-odd} involves only three Dirichlet $L$-values and the absolutely convergent Euler product $G_{K_1}(1)/G_{K_1'}(1)$, accounts for most of $\mathfrak M_p$.  Since the degrees of $K_j$ and $K_j'$ grow like $4^j$ (with $n_j'=4^j$ for $p$ odd and $n_j'=2^{2j-1}$ for $p=2$ and $j\geq3$), the residues are out of reach for large $j$, so Proposition~\ref{prop:Mp} does not by itself give certified values of $C_p$.
\end{remark}

Theorem~\ref{thm:second} has a geometric reading.  Throughout, the endomorphism algebra of an abelian variety $A$ over $\F_q$ means $\operatorname{End}^0_{\F_q}(A)=\operatorname{End}_{\F_q}(A)\otimes\Q$, the algebra of endomorphisms defined over $\F_q$; the geometric endomorphism algebra behaves quite differently.  If $h$ is the minimal polynomial of the Weil number $\pi$ of a simple abelian variety $A$ over $\F_q$, then the characteristic polynomial of Frobenius is $h^e$, where $e$ is the order of $\operatorname{End}^0_{\F_q}(A)$ in the Brauer group of its centre $\Q(\pi)$; thus $2\dim A=e\,[\Q(\pi):\Q]$, and $\operatorname{End}^0_{\F_q}(A)$ is a central division algebra of degree $e$ over $\Q(\pi)$ \cite{Tate,Waterhouse}.  We call $e$ the \emph{Honda--Tate exponent} of $A$.  Over a square field, the endomorphism algebra of a simple supersingular abelian variety is commutative when its Honda--Tate exponent is $1$ and is a quaternion algebra over its centre when the exponent is $2$.

\begin{corollary}[Non-commutative endomorphism algebras]\label{cor:noncomm}
Let $q=p^n$ with $n$ even.  The number of simple supersingular isogeny classes over $\F_q$ of dimension at most $x$ whose endomorphism algebra $\operatorname{End}^0_{\F_q}(A)$ is non-commutative is exactly $\mathcal O_p(x)$.  Hence it is asymptotic to $C_px/(\log x)^{1-\delta_p}$, and such classes form a proportion $(C_p/(2\A)+o(1))(\log x)^{-(1-\delta_p)}$ of all simple supersingular classes of dimension at most $x$.
\end{corollary}

\begin{proof}
The class with Weil number $\sqrt q\,\zeta_m$ has exponent $2$ exactly when $\rho_p(m)$ is odd, and its dimension is then $\ph(m)$; this includes $m=1,2$, where the dimension is $1$.  So the classes in question correspond to the $m$ with $\rho_p(m)$ odd and $\ph(m)\leq x$.  The total number of classes is asymptotic to $2\A x$ by Theorem~\ref{thm:D}.
\end{proof}

Over a nonsquare field, by contrast, the only simple supersingular class with non-commutative endomorphism algebra is the real class of dimension $2$.

\begin{table}[ht]
\centering
\caption{The ratio $\mathcal O_p(y)(\log y)^{1-\delta_p}/y$ and its limit $C_p$.}
\label{tab:second}
\begin{tabular}{crrrrr}
\toprule
$p$ & $y=10^4$ & $y=10^5$ & $y=10^6$ & $y=2\cdot10^6$ & $C_p$ \\
\midrule
$2$  & $0.5090$ & $0.5055$ & $0.5023$ & $0.5016$ & $0.4870$ \\
$3$  & $0.5123$ & $0.5137$ & $0.5119$ & $0.5116$ & $0.5022$ \\
$5$  & $0.6099$ & $0.6110$ & $0.6091$ & $0.6080$ & $0.5969$ \\
$7$  & $0.8401$ & $0.8191$ & $0.8156$ & $0.8145$ & $0.7887$ \\
$13$ & $0.9693$ & $0.9511$ & $0.9498$ & $0.9479$ & $0.9198$ \\
\bottomrule
\end{tabular}
\end{table}

\section{Base change and descent}\label{sec:basechange}

Let $q=p^n$ with $n$ odd.  We use the cyclotomic families of \cite{SinghExact}: for $t\geq1$,
\begin{equation}
  \mathcal F_+(t)=\{\sqrt q\,\xi:\xi\text{ primitive of order }4t\},
\end{equation}
and for odd $t\geq1$,
\begin{equation}
  \mathcal F_-(t)=\{\sqrt{-q}\,\xi:\xi\text{ primitive of order }4t\}.
\end{equation}
These families partition the supersingular Weil $q$-numbers and are Galois-stable.  A family consists of one Galois orbit, unless it is \emph{exceptional}, in which case it consists of two orbits of half the size.  For $p$ odd, the exceptional families are $\mathcal F_+(t)$ with $t$ odd, $p\mid t$, $q\equiv3\pmod4$, and $\mathcal F_-(t)$ with $p\mid t$, $q\equiv1\pmod4$.  For $p=2$ they are the $\mathcal F_+(t)$ with $t\equiv2\pmod4$.

It is convenient to index the families by a single integer $m\geq1$:
\begin{equation}
  \mathcal F(m)=
  \begin{cases}
  \mathcal F_+(m/2),&m\text{ even},\\
  \mathcal F_-(m),&m\text{ odd}.
  \end{cases}
\end{equation}
Over $\F_{q^2}$, let $B_m$ denote a simple supersingular abelian variety with Weil number $q\zeta_m$.  Its dimension is $e_p(m)\ph(m)/2$, where $e_p(m)=1$ if $\rho_p(m)$ is even and $e_p(m)=2$ if $\rho_p(m)$ is odd \cite[Section~3]{SinghExact}, so that $e_p(m)$ is the Honda--Tate exponent of $B_m$; for $m\leq2$ one has $\rho_p(m)=1$, and the dimension is $1$.  The $B_m$, $m\geq1$, represent all simple supersingular isogeny classes over $\F_{q^2}$.

\begin{theorem}[Quadratic base change]\label{thm:E}
Let $q=p^n$ with $n$ odd, and let $A$ be a simple supersingular abelian variety over $\F_q$ whose Weil number $\pi$ lies in $\mathcal F(m)$.
\begin{enumerate}
\item $A\times_{\F_q}\F_{q^2}$ is isogenous to $B_m^{\,r}$, where $r=2$ if $m=1$, or if $\mathcal F(m)$ is not exceptional and $\rho_p(m)$ is even, and $r=1$ otherwise.
\item Consequently, for every $m\geq1$, the simple supersingular isogeny class of $B_m$ over $\F_{q^2}$ is the isotypic type of the base change of exactly one simple class over $\F_q$ if $\mathcal F(m)$ is not exceptional, and of exactly two if it is.
\item The two classes in an exceptional family are quadratic isogeny twists of each other.
\end{enumerate}
\end{theorem}

\begin{proof}
The base change of a simple abelian variety with Weil number $\pi$ to $\F_{q^2}$ is isogenous to a power of the simple abelian variety with Weil number $\pi^2$; see \cite[\S3.4]{DKRV}.

Let $\pi=\sqrt q\,\xi\in\mathcal F_+(t)$, so $m=2t$.  Then $\pi^2=q\xi^2$, and $\xi^2$ is primitive of order $2t=m$.  Let $\pi=\sqrt{-q}\,\xi\in\mathcal F_-(t)$ with $t=m$ odd.  Then $\pi^2=-q\xi^2$; here $\xi^2$ has order $2t$ with $t$ odd, so $-\xi^2$ has order $t=m$.  In both cases $\pi^2$ is conjugate to $q\zeta_m$, and $A\times\F_{q^2}\sim B_m^{\,r}$ with $r=\dim A/\dim B_m$.

It remains to compute $r$.  In both cases $\ph(4t)=2\ph(m)$.  If $m=1$, then $\pi=\pm\sqrt q$, $\dim A=2$, and $\dim B_1=1$, so $r=2$.  If $m=2$, then $\pi=\pm\sqrt{-q}$, and $\dim A=\dim B_2=1$.  Let $m\geq3$.  The Honda--Tate exponent of $A$ is $1$ \cite{SinghExact}, so $\dim A$ is half the size of the orbit of $\pi$: it equals $\ph(m)$ if $\mathcal F(m)$ is not exceptional and $\ph(m)/2$ if it is.  Dividing by $\dim B_m=e_p(m)\ph(m)/2$ gives $r=2/e_p(m)$ in the first case and $r=1/e_p(m)$ in the second.  Exceptional families have $e_p(m)=1$, and hence $r=1$: if $p$ is odd then $p\mid m$, so $\ph(p^a)$ is even and $\rho_p(m)$ is even; if $p=2$ then $m=2t$ with $t\equiv2\pmod4$, so $4$ exactly divides $m$ and $\ph(4)=2$ divides $\rho_2(m)$.  This proves (1), and (2) follows because each $m\geq1$ indexes exactly one family.

For (3), let $\pi$ lie in an exceptional family.  The family is stable under $\pi\mapsto-\pi$.  The orbits of $\pi$ and of $\pi^2$ have the same size $\ph(m)$, so squaring is injective on the orbit of $\pi$; hence $-\pi$ is not conjugate to $\pi$ and lies in the other orbit.  The class with Weil number $-\pi$ is the class of the quadratic twist.
\end{proof}

Theorem~\ref{thm:E} also gives the count over $\F_q$ a form that is uniform in the two types of families.

\begin{corollary}\label{cor:uniform}
Let $q=p^n$ with $n$ odd.  Then
\begin{equation}
\begin{aligned}
  G_{q,g}={}&\#\{m:\ph(m)=g,\ \mathcal F(m)\text{ not exceptional}\}\\
  &+2\,\#\{m:\ph(m)=2g,\ \mathcal F(m)\text{ exceptional}\}-\delta_{g,1}+\delta_{g,2}.
\end{aligned}
\end{equation}
\end{corollary}

\begin{proof}
A class in a non-exceptional family $\mathcal F(m)$ has dimension $\ph(m)$; this was shown for $m\geq3$ in the proof of Theorem~\ref{thm:E} and holds for $m=2$, where the dimension is $1$.  The exception is the real class $m=1$, which has dimension $2$ and not $1$.  Each exceptional family $\mathcal F(m)$ contributes two classes of dimension $\ph(m)/2$.
\end{proof}

Theorem~\ref{thm:E} has an asymptotic consequence.  Say that a simple supersingular class over $\F_{q^2}$ \emph{descends} to $\F_q$ if it contains the base change of an abelian variety over $\F_q$; such a variety is necessarily simple.

\begin{corollary}[Proportion of classes that descend]\label{cor:descent}
Let $q=p^n$ with $n$ odd.  Among the simple supersingular isogeny classes over $\F_{q^2}$ of dimension at most $x$, the proportion that descend to $\F_q$ tends, as $x\to\infty$, to
\begin{equation}
  \frac{p}{3(p^2-p+1)}\quad(p\text{ odd}),\qquad\frac16\quad(p=2).
\end{equation}
Moreover, the proportion of descending classes that have exactly two classes over $\F_q$ above them tends to $1$.
\end{corollary}

\begin{proof}
By Theorem~\ref{thm:E}, the class of $B_m$ descends exactly when $r=1$: when $\mathcal F(m)$ is exceptional, or when $\mathcal F(m)$ is not exceptional, $m\geq2$, and $\rho_p(m)$ is odd.  The number of $m$ of the second kind with $\dim B_m\leq x$ is at most $\mathcal O_p(x)=o(x)$ by Lemma~\ref{lem:oddrare}.  For exceptional $m$ one has $\dim B_m=\ph(m)/2$.  If $p$ is odd, the exceptional $m$ are the odd multiples of $p$ when $q\equiv1\pmod4$, and their doubles when $q\equiv3\pmod4$; in either case (since $\ph(2t)=\ph(t)$ for odd $t$) Corollary~\ref{cor:densities} shows that the number with $\ph(m)\leq2x$ is asymptotic to $\tfrac23\kappa_p\A x$.  If $p=2$, the exceptional $m$ are those with $m\equiv4\pmod8$, and Proposition~\ref{prop:local} with $E_2=\{2\}$ gives $\tfrac16\A\cdot2x=\tfrac13\A x$.  By Theorem~\ref{thm:D}, the total number of classes of dimension at most $x$ is asymptotic to $2\A x$.  Dividing gives the two limits, and the last statement holds because the exceptional $m$ are the ones with two classes above them.
\end{proof}

The limits in Corollary~\ref{cor:descent} are approached slowly, and Theorem~\ref{thm:second} gives the rate.

\begin{corollary}[Rate of convergence]\label{cor:descent2}
Let $q=p^n$ with $n$ odd, and let $\eta_p$ denote the limit in Corollary~\ref{cor:descent}, so $\eta_p=p/(3(p^2-p+1))$ for $p$ odd and $\eta_2=\tfrac16$.  Among the simple supersingular classes over $\F_{q^2}$ of dimension at most $x$, the proportion that descend to $\F_q$ is
\begin{equation}\label{eq:descent2}
  \eta_p+\frac{C_p(1+\eta_p)}{2\A}\cdot\frac{1+o(1)}{(\log x)^{1-\delta_p}},
\end{equation}
and the proportion of descending classes that have two classes over $\F_q$ above them is
\begin{equation}\label{eq:two-above}
  \Bigl(1+\frac{C_p+o(1)}{2\A\,\eta_p\,(\log x)^{1-\delta_p}}\Bigr)^{-1}.
\end{equation}
\end{corollary}

\begin{proof}
Write $L(x)=(\log x)^{-(1-\delta_p)}$.  By the proof of Corollary~\ref{cor:descent}, the descending classes of dimension at most $x$ are of two kinds.  The exceptional $m$ with $\ph(m)\leq2x$ number $2\eta_p\A x+O_p(x\exp(-c\sqrt{\log x\,\log\log x}))$ by Proposition~\ref{prop:local}.  The non-exceptional $m\geq2$ with $\rho_p(m)$ odd have $\dim B_m=\ph(m)$, and no exceptional $m$ has $\rho_p(m)$ odd, so they number $\mathcal O_p(x)-1=(C_p+o(1))xL(x)$ by Theorem~\ref{thm:second}.  The total number of classes of dimension at most $x$ is $2\A x-(C_p+o(1))xL(x)$, again by Theorem~\ref{thm:second}.  Hence the proportion that descend is
\begin{equation}
  \frac{2\eta_p\A+(C_p+o(1))L(x)}{2\A-(C_p+o(1))L(x)}
  =\eta_p+\frac{C_p(1+\eta_p)}{2\A}\,(1+o(1))\,L(x),
\end{equation}
and the proportion of descending classes that are exceptional is $2\eta_p\A/(2\eta_p\A+(C_p+o(1))L(x))$.
\end{proof}

\begin{remark}
For $x=10^6$ and $p=2,3,5,7,13$, the proportion of classes that descend is $0.190$, $0.169$, $0.109$, $0.094$, $0.073$, against the limits $0.167$, $0.143$, $0.079$, $0.054$, $0.028$; and the share of descending classes with two classes above them is $0.89$, $0.86$, $0.74$, $0.60$, $0.39$.  The main terms of \eqref{eq:descent2} and \eqref{eq:two-above} give $0.070$ and $0.40$ for $p=13$, so the slow approach to the limits is explained by the factor $(\log x)^{-2/3}$.
\end{remark}

The quadratic case extends to every degree.  To state the result uniformly, index the simple supersingular classes over a finite field $\F$ of characteristic $p$ by integers $m\geq1$, as follows.  If $\#\F$ is a square, the class of index $m$ is the one with Weil number $\sqrt{\#\F}\,\zeta_m$, and we put $d_\F(m)=e_p(m)\ph(m)/2$; here $e_p(1)=e_p(2)=2$.  If $\#\F$ is not a square, a class has index $m$ if its Weil number lies in $\mathcal F(m)$; there are one or two such classes, and we put $d_\F(m)=2$ if $m=1$, $d_\F(m)=\ph(m)/2$ if $\mathcal F(m)$ is exceptional, and $d_\F(m)=\ph(m)$ otherwise.  In each case $d_\F(m)$ is the dimension of a class of index $m$.

\begin{theorem}[Base change in arbitrary degree]\label{thm:general}
Let $q=p^n$ and $k\geq1$, and let $A$ be a simple supersingular abelian variety over $\F_q$ of index $m$.  Put
\begin{equation}
  m'=
  \begin{cases}
  m/\gcd(m,k),&n\text{ even or }k\text{ odd},\\
  m/\gcd(m,k/2),&n\text{ odd and }k\text{ even}.
  \end{cases}
\end{equation}
Then $A\times_{\F_q}\F_{q^k}$ is isogenous to $B^r$, where $B$ is a simple supersingular abelian variety over $\F_{q^k}$ of index $m'$ and
\begin{equation}
  r=\frac{d_{\F_q}(m)}{d_{\F_{q^k}}(m')} .
\end{equation}
\end{theorem}

\begin{proof}
Let $\pi$ be the Weil number of $A$.  The base change is isogenous to a power of the simple abelian variety $B$ with Weil number $\pi^k$, and $r=\dim A/\dim B$, so it suffices to find the index of $\pi^k$.

If $n$ is even, then $\pi$ is conjugate to $\sqrt q\,\zeta_m$, and $\pi^k$ to $\sqrt{q^k}\,\zeta_m^k$, where $\zeta_m^k$ has order $m/\gcd(m,k)$.

If $n$ is odd and $k$ is even, then $\pi^2$ is conjugate to $q\zeta_m$ by the proof of Theorem~\ref{thm:E}, so $\pi^k=(\pi^2)^{k/2}$ is conjugate to $\sqrt{q^k}\,\zeta_m^{k/2}$, and $\zeta_m^{k/2}$ has order $m/\gcd(m,k/2)$.

Let $n$ and $k$ be odd, so that $q^k$ is not a square.  If $\pi=\sqrt q\,\xi\in\mathcal F_+(t)$, then $\pi^k=\sqrt{q^k}\,\xi^k$, and $\xi^k$ has order $4t/\gcd(4t,k)=4t/\gcd(t,k)$.  If $\pi=\sqrt{-q}\,\xi\in\mathcal F_-(t)$ with $t$ odd, then $\pi^k=(-q)^{(k-1)/2}\sqrt{-q}\,\xi^k=\pm\sqrt{-q^k}\,\xi^k$, where $\xi^k$ has order $4t'$ with $t'=t/\gcd(t,k)$ odd, and the sign can be absorbed into $\xi^k$.  So $\pi^k$ lies in the family of the same sign with parameter $t/\gcd(t,k)$; in terms of the index $m$, which is $2t$ or $t$, this is $m'=m/\gcd(m,k)$.
\end{proof}

\begin{corollary}[Splitting field]\label{cor:split}
Let $A$ be a simple supersingular abelian variety over $\F_q$ of index $m$ and dimension $g$.
\begin{enumerate}
\item Put $k_0=m$ if $q$ is a square and $k_0=2m$ otherwise.  Then $A\times\F_{q^k}$ is isogenous to $E^g$ for a supersingular elliptic curve $E$ over $\F_{q^k}$ whose Frobenius endomorphism is multiplication by $\sqrt{q^k}$, if and only if $k_0$ divides $k$.
\item Put $k_1=m/\gcd(m,2)$ if $q$ is a square and $k_1=2m/\gcd(m,2)$ otherwise.  Then $A\times\F_{q^k}$ is isogenous to $E^g$ for a supersingular elliptic curve $E$ over $\F_{q^k}$ whose Frobenius endomorphism is multiplication by $\sqrt{q^k}$ or by $-\sqrt{q^k}$, if and only if $k_1$ divides $k$.
\end{enumerate}
\end{corollary}

\begin{proof}
An elliptic curve with Frobenius $\pm\sqrt{q^k}$ exists only if $q^k$ is a square, and its class then has index $1$ for the sign $+$ and index $2$ for the sign $-$; both classes have dimension $1$.  By Theorem~\ref{thm:general}, if $q$ is a square then $m'=m/\gcd(m,k)$, which equals $1$ exactly when $m\mid k$, and lies in $\{1,2\}$ exactly when $m\mid2k$, that is, when $k_1\mid k$.  If $q$ is not a square, then $k$ must be even and $m'=m/\gcd(m,k/2)$, which equals $1$ exactly when $2m\mid k$, and lies in $\{1,2\}$ exactly when $m\mid k$; together with $2\mid k$ this is $k_1\mid k$.
\end{proof}

An elliptic curve whose Frobenius is $\pm\sqrt{q^k}$ has all of its geometric endomorphisms defined over $\F_{q^k}$.  Thus $k_1$ is the degree of the smallest extension of $\F_q$ over which $A$ becomes isogenous to a power of such a curve, and the index $m$, which governs the counting formulas through $\ph(m)$, equals this degree up to a factor $1$, $2$, or $\tfrac12$.  For example, if $q$ is a square and $m=2$, then $A$ is already an elliptic curve with Frobenius $-\sqrt q$, and $k_1=1$ while $k_0=2$.

\begin{remark}[Relation to earlier work]
Xue, Yang, and Yu \cite[Remark~6.8; see also Theorem~6.7]{XYY} construct a bijection between the supersingular Weil numbers, and hence between the supersingular isogeny classes, over $\F_{p^a}$ and $\F_{p^{a'}}$ when $a\equiv a'\pmod2$; this explains why $G_{p^n,g}$ depends only on $p$ and the parity of $n$, but it is not induced by base change.  By \cite[Corollary~3.4]{DKRV}, two simple abelian varieties of the same dimension are isogeny twists of each other, that is, become isogenous over a finite extension, exactly when their Weil numbers differ by a root of unity up to conjugacy, so any two simple supersingular abelian varieties over $\F_q$ of the same dimension become isogenous over a finite extension; Theorem~\ref{thm:E} makes the quadratic case explicit.  The behaviour of normalized Weil numbers of supersingular abelian varieties under extensions and twists is also studied by Karemaker and Pries \cite{KP}; the integer $k_1$ of Corollary~\ref{cor:split} is the $\F_q$-period of $A$ in their terminology.
\end{remark}

Theorem~\ref{thm:E} was checked by computer for $q=p\leq13$ and all Weil numbers $\sqrt p\,\zeta$ with $\zeta$ of order $N$, $\ph(N)\leq16$.  Theorem~\ref{thm:general} was checked for $p\leq7$, starting from $\F_p$ with $\ph(N)\leq8$ and $k\in\{3,4,5,6,8,9,12\}$, and from $\F_{p^2}$ with $\ph(m)\leq8$ and $k\in\{2,3,4,6,9,12\}$.  In each case the polynomial whose roots are the powers $\pi^k$ was factored, and both the index $m'$ and the multiplicity $r$ were compared with the prediction.  Corollary~\ref{cor:split} was checked in the same way for $p\leq7$, all classes over $\F_p$ and $\F_{p^2}$ with $\ph\leq8$, and all $k\leq64$, by testing whether $\pi^k=\pm\sqrt{q^k}$.

\section{Open questions}\label{sec:questions}

\begin{question}[Values in a fixed characteristic]
Fix $p$ and let $n$ be odd.  Does $g\mapsto G_{p^n,g}$ take every value $k\geq2$?  Corollary~\ref{cor:values}(1) gives each $k$ for all but finitely many $p$, with an exceptional set depending on $k$.  The value $1$ is taken at $g=1$ for every $p\geq5$.  For $3\leq g\leq10^6$, the values not taken among $0\leq k<60$ are $\{1,2,3\}$ for $p=2$, $\{1,3\}$ for $p=5$, and $\{1\}$ for $p\in\{3,7,11,13\}$.  For $p=2$ and $g\geq3$ one has $G_{2^n,g}=\alpha_8(g)+4\nu(g)$, so a value $k\leq3$ requires a totient $g$ with no odd preimage and exactly $k$ preimages divisible by $8$.
\end{question}

\begin{question}[The value $1$]
Are there $g\geq3$ and a prime $p$ with $G_{p^n,g}=1$ for $n$ odd?  Without computation, Theorem~\ref{thm:one} gives $g\geq455112$ for $p$ odd; the computer-assisted bounds of Remark~\ref{rem:one-certified} give $g\geq4\cdot10^{140}$ (and $g\geq10^{1000}$ for $p\geq5$).  More modestly, can cases~(1)(c) and~(2)(b) of Proposition~\ref{prop:one-reduction} be eliminated unconditionally, so that $G_{p^n,g}=1$ for $g\geq3$ would imply a counterexample to Carmichael's conjecture?
\end{question}

\begin{question}[Positive dimensions for $p=2$]
Does every totient $g\geq3$ have a preimage under $\ph$ that is odd or divisible by $8$?  Equivalently, for $n$ odd, is $\{g\geq3:G_{2^n,g}>0\}$ the set of totients $g\geq3$?  This holds for $g<910224$, and for $g<2\cdot10^{1000}$ by the computer-assisted extension in Remark~\ref{rem:two-totient}.  As noted there, a positive answer would imply Carmichael's conjecture.
\end{question}

\begin{question}[The constant $C_p$]
Proposition~\ref{prop:Mp} expresses the constant $\mathfrak M_p$ of Lemma~\ref{lem:P}, and hence $C_p$, as a convergent infinite product of normalized Dedekind zeta residues of the fields $\Q(\zeta_{2^j},p^{1/2^j})$ and $\Q(\zeta_{2^{j+1}},p^{1/2^j})$.  Is there a finite closed form for $\mathfrak M_p$ or $C_p$ in terms of classical constants?  Independently of this, can $C_p$ be computed with certified error bounds?
\end{question}

\subsection*{Computations}
The numerical data in Tables~\ref{tab:mean}--\ref{tab:second} and the computer checks described in Sections~\ref{sec:fibre}--\ref{sec:basechange} were produced with Python programs using NumPy and SymPy; the zeta residues in the remark following Proposition~\ref{prop:Mp} were computed with PARI/GP.  The same programs produced the numerical data quoted in the remarks of Section~\ref{sec:vanishing} and in Section~\ref{sec:questions}.  The programs, and the case trees behind Remarks~\ref{rem:one-certified} and~\ref{rem:two-totient}, are available from the author on request.

\section*{Acknowledgements}

The author used ChatGPT (OpenAI) to explore mathematical ideas, refine arguments, assist with computational checks, and improve the exposition. The author takes full responsibility for the correctness and originality of the work.

\end{document}